\documentclass{amsart}

\usepackage[T1]{fontenc}
\usepackage{lmodern}
\usepackage{amsmath,amssymb,amsthm,mathtools}
\usepackage{indentfirst}
\usepackage{CJKutf8}

\usepackage[a4paper,margin=27mm]{geometry}
\usepackage{microtype}
\usepackage{enumitem,needspace}
\usepackage[colorlinks=true,linkcolor=blue,citecolor=black,urlcolor=black]{hyperref}
\newcommand{\D}{\mathbb D}
\newcommand{\C}{\mathbb C}
\newcommand{\M}{M(H^\infty)}
\newcommand{\Fix}{\operatorname{Fix}}
\DeclareMathOperator{\dist}{dist}
\newtheorem{theorem}{Theorem}[section]
\newtheorem{lemma}[theorem]{Lemma}
\newtheorem{proposition}[theorem]{Proposition}
\newtheorem{corollary}[theorem]{Corollary}
\theoremstyle{definition}

\theoremstyle{remark}
\newtheorem{remark}[theorem]{Remark}
\newtheorem{example}[theorem]{Example}
\numberwithin{equation}{section}
\setlist[enumerate]{leftmargin=*,itemsep=3pt}
\hypersetup{pdftitle={Spectra of composition operators on H-infinity},pdfauthor={Ren-Yu Chen and Yong-Xin Gao}}
\title{Spectra of composition operators on $H^\infty$}

\author{Ren-Yu Chen}
\address{Ren-Yu Chen\\School of Mathematics, Tianjin University, Tianjin 300350, P.R. China}
\email{chenry@tju.edu.cn}

\author{Yong-Xin Gao}
\address{Yong-Xin Gao\\
School of Mathematical Sciences and LPMC, Nankai University, Tianjin 300071, P.R. China.}
\email{ygao@nankai.edu.cn}


\begin{document}
\begin{CJK}{UTF8}{gbsn}

\begin{abstract}
This paper determines the spectra of all composition operators on $H^\infty(\D)$. We first prove that for nonautomorphic $\varphi$, the spectrum of $C_\varphi$ is the closed unit disk if and only if the extension map of $\varphi$ on the maximal ideal space fails to fix its core pointwise. This always occurs in the hyperbolic case. For parabolic symbols for which the core is fixed pointwise, the spectrum consists of zero and a family of logarithmic spirals determined by two asymptotic slopes of an iteration model of $\varphi$.
\end{abstract}

\maketitle

\section{Introduction}

Let $\D=\{z\in\C:|z|<1\}$ be the unit disk, and let $H^\infty=H^\infty(\D)$
be the Banach space of bounded analytic functions on $\D$, with norm
\[
 \|f\|_\infty=\sup_{z\in\D}|f(z)|.
\]
Every analytic self-map $\varphi:\D\to\D$ induces a composition
operator $C_\varphi$ on $H^\infty$, defined by
\[
 C_\varphi f=f\circ\varphi,\qquad f\in H^\infty.
\]
Such an operator is a contraction, so
$\sigma(C_\varphi)\subset\overline\D$.
We write $\varphi_n$ for the $n$-th iterate of $\varphi$, with
$\varphi_0=\operatorname{id}_{\D}$, and put $V_n=\varphi_n(\D)$.

The self-map $\varphi$ is called \emph{elliptic} if it has a fixed
point in $\D$, and non-elliptic otherwise. In the latter case,
the Denjoy--Wolff theorem gives a unique point $\eta\in\partial\D$
such that $\varphi_n\to\eta$ locally uniformly on $\D$.
The angular limit of $\varphi$ at $\eta$ equals $\eta$, and its angular
derivative satisfies $0<\varphi'(\eta)\le1$.
This point is called the Denjoy--Wolff point of $\varphi$.
A non-elliptic map is called \emph{hyperbolic} if
$\varphi'(\eta)<1$, and \emph{parabolic} if $\varphi'(\eta)=1$;
see~\cite{CowenMacCluer}.

The spectral theory of composition operators on $H^\infty$ dates
back to Swanton's work~\cite{Swanton1976} on compact composition
operators in the 1970s. Over the following decades, spectra were
determined for several classes of symbols. However, a complete spectral
description for arbitrary composition operators remained a distant goal.

For automorphic symbols, the spectra are described by Allen, Le and
Pons~\cite{AllenLePons}: if $\varphi$ fixes $\eta\in\D$, then
\[
 \sigma(C_\varphi)=\overline{\{\varphi'(\eta)^n:n\ge0\}};
\]
otherwise $\sigma(C_\varphi)=\partial\D$.
For nonautomorphic symbols, Zheng~\cite{Zheng} gave a complete
spectral classification in the elliptic case in 2002.
The boundary Denjoy--Wolff case is more delicate, and the available
results have been limited to examples of composition operators with
specific symbols. For example, G\"ul~\cite{Gul} computed essential
spectra for a class
of perturbations of translations. Further related spectral results
for composition operators on $H^\infty$ and other related algebras can be found
in~\cite{FeinsteinKamowitz1999,GalindoGamelinLindstrom2009,Yakes2016}.

The aim of this paper is to give a complete description of the spectra
of composition operators on $H^\infty$. We approach this problem through
the structure of $H^\infty$ as a unital commutative Banach algebra.
Let $\M$ denote the maximal ideal space of $H^\infty$, consisting of all
nonzero multiplicative linear functionals on $H^\infty$.
Equipped with the weak-$*$ topology inherited from $(H^\infty)^*$,
$\M$ is a compact Hausdorff space.
Each point $z\in\D$ can be identified with the evaluation functional
$f\mapsto f(z)$. Under this identification, Carleson's corona theorem
states that $\D$ is weak-$*$ dense in $\M$; see~\cite{Garnett}.
For each $f\in H^\infty$, its \emph{Gelfand transform} is defined by
\[
 \widehat f(m)=m(f),\qquad m\in\M.
\]
It is the unique continuous extension of $f$ from $\D$ to $\M$.

Since $C_\varphi$ is a unital algebra endomorphism of $H^\infty$,
$\varphi$ extends to a map $\Phi:\M\to\M$ given by
\[
 \Phi(m)(f)=m(f\circ\varphi),
 \qquad m\in\M,\quad f\in H^\infty.
\]
The identity $\widehat f\circ\Phi=\widehat{f\circ\varphi}$ shows that
$\Phi$ is continuous and coincides with $\varphi$ on $\D$.
The density of $\D$ shows that this continuous extension is unique.
 
The results in this paper reveal a close connection between the
spectrum of $C_\varphi$ and the dynamics of the extension $\Phi$ of
$\varphi$ on $\M$. More precisely, define the core $K_\Phi$ of
$\Phi$ by
\[
 K_\Phi=\bigcap_{n\ge0}\Phi_n(\M),
\]
where $\Phi_n$ denotes the $n$-th iterate of $\Phi$, and write
\[
 \Fix(\Phi)=\{m\in\M:\Phi(m)=m\}
\]
for the fixed-point set of $\Phi$. Since every fixed point belongs to
$K_\Phi$, the equality $K_\Phi=\Fix(\Phi)$ holds if and only if the core $K_\Phi$
is fixed pointwise. Our first theorem shows that these two sets
characterize exactly when the spectrum is the whole closed unit disk.

\begin{theorem}\label{thm:disk-core}
Let $\varphi$ be a nonautomorphic analytic self-map of $\D$. Then
\[
 \sigma(C_\varphi)=\overline\D
 \quad\Longleftrightarrow\quad K_\Phi\ne\Fix(\Phi),
\]
where $\sigma(C_\varphi)$ denotes the spectrum of $C_\varphi$
on $H^\infty$.
\end{theorem}

This theorem will be contained in the statement of Theorem \ref{thm:dichotomy}.

A particularly important remark on this theorem is that it
completely determines the spectra of composition operators induced
by hyperbolic nonautomorphic symbols:
\[
 \varphi\text{ is hyperbolic and nonautomorphic}
 \quad\Longrightarrow\quad
 \sigma(C_\varphi)=\overline\D.
\]
Indeed, we shall prove in Section~\ref{sec:classification} that,
for every hyperbolic $\varphi$, the induced map $\Phi$ has no fixed
point in $\M$. Since $K_\Phi$ is always nonempty, the conclusion follows
directly from Theorem~\ref{thm:disk-core}; see Corollary~\ref{cor:hyperbolic}.

We will also show that, for nonautomorphic symbols, the complementary condition
$\sigma(C_\varphi)\ne\overline\D$
is equivalent to $C_\varphi$ being a Ritt operator. This necessary and sufficient condition
also yields a rigidity result for the Ritt property of composition
operators, stated as Corollary~\ref{cor:composition-ritt}.

\par\bigskip
Building on this characterization, the next theorem describes the
complementary case, in which the core $K_\Phi$ is fixed pointwise.

\begin{theorem}\label{thm:classification}
Let $\varphi$ be a nonautomorphic analytic self-map of $\D$.
Suppose that $K_\Phi=\Fix(\Phi)$.
\begin{enumerate}[label=\textup{(\roman*)},ref=\textup{(\roman*)}]
\item If $\varphi$ is elliptic with fixed point $\eta\in\D$, then
\[
 \sigma(C_\varphi)=\{0,1\}\cup\{\varphi'(\eta)^k:k\ge1\}.
\]
This case occurs exactly when $V_N=\varphi_N(\D)$ is relatively compact in $\D$
for some $N\ge1$.

\item If $\varphi$ is non-elliptic, then it must be parabolic.
There exist a fundamental set $U$ for $\varphi$ with
\[
 V_N\subset U\subset\D
\]
for some $N\ge1$, a Lipschitz function $g:\mathbb R\to\mathbb R$,
and a conformal map
\[
 h:U\to\Omega_g=\{x+iy:x>g(y)\}
\]
such that $h\circ\varphi=h+1$ on $U$.
Then the limits
\[
 a=\lim_{t\to\infty}\frac{\sup_{y\in\mathbb R}[g(y+t)-g(y)]}{t},
 \qquad
 b=\lim_{t\to\infty}\frac{\inf_{y\in\mathbb R}[g(y+t)-g(y)]}{t}
\]
exist, and
\begin{equation}\label{eq:classification-spirals}
 \sigma(C_\varphi)=\{0\}\cup
 \{\operatorname{e}^{-r(1+ic)}:r\ge0,\ b\le c\le a\}.
\end{equation}
\end{enumerate}
\end{theorem}

Case \textup{(i)} of Theorem~\ref{thm:classification} provides a new
perspective on Zheng's spectral characterization in the elliptic
case~\cite{Zheng}. In case \textup{(ii)}, $a$ and $b$ are the upper and
lower asymptotic slopes of the curve $x=g(y)$, which is the boundary
of the model domain $\Omega_g$.
When $a=b$, formula~\eqref{eq:classification-spirals} gives one
logarithmic spiral with endpoint $0$; when $a>b$, it gives the family
between the two extreme slopes.

In case \textup{(ii)} of Theorem~\ref{thm:classification}, if $\varphi$
is analytic at its Denjoy--Wolff point $\eta\in\partial\D$, then the
spectral formula takes a much simpler form: we shall prove that
\[
 a=b=\frac{\operatorname{Im}(\eta\varphi''(\eta))}
          {\operatorname{Re}(\eta\varphi''(\eta))}
\]
in this case. Thus, the spectrum is completely determined by the second derivative
of $\varphi$ at its Denjoy--Wolff point;
see Theorem~\ref{thm:analytic-parabolic}.

\par\bigskip
The paper is organized as follows.
Section~\ref{sec:eventual} studies how the dynamics of $\Phi$ affect
the spectrum of $C_\varphi$. For non-elliptic symbols, we show that
$\sigma(C_\varphi)\ne\overline\D$ forces $\varphi$ to be univalent
on some iterate image $V_n$.
Section~\ref{sec:translation} treats the spectral problem for univalent
non-elliptic maps through their translation models, working with
translation operators on plane domains.
In Section~\ref{sec:models}, we use iteration models to transfer the
results of Section~\ref{sec:translation} back to the disk and prove
Theorem~\ref{thm:dichotomy}.
Section~\ref{sec:classification} proves Theorem~\ref{thm:classification},
treating the elliptic, hyperbolic, and parabolic cases separately.
Finally, Section~\ref{sec:examples} gives a spectral formula for parabolic
symbols that are analytic at their Denjoy--Wolff point and presents explicit examples.

\section{Eventual univalence of non-elliptic self-maps}\label{sec:eventual}

For non-elliptic symbols, we prove in this section that
$\sigma(C_\varphi)\ne\overline\D$ forces $\varphi$ to be univalent on
some iterate image $V_n=\varphi_n(\D)$. 

The definition of $K_\Phi$ shows that it is nonempty and that
$\Phi(K_\Phi)\subset K_\Phi$.
Conversely, for $m\in K_\Phi$, the compact sets
\[
 \Phi^{-1}(\{m\})\cap\Phi_n(\M)
\]
are nonempty for $n\ge0$. Their intersection supplies a preimage
of $m$ in $K_\Phi$. Hence
\[
 \Phi(K_\Phi)=K_\Phi.
\]

For $f\in H^\infty$, write
\[
 \|f\|_{K_\Phi}=\sup_{m\in K_\Phi}|\widehat f(m)|.
\]
This is the supremum norm of the restriction
$\widehat f|_{K_\Phi}$. Since the supremum of $|\widehat f|$ over $\Phi_n(\M)$ equals
$\|C_\varphi^nf\|_\infty$, we have
\begin{equation}\label{ev:seminorm}
 \|f\|_{K_\Phi}
 =\lim_{n\to\infty}\|C_\varphi^nf\|_\infty.
\end{equation}

Put
\[
 \mathcal A_\varphi
 =\overline{\{\widehat f|_{K_\Phi}:f\in H^\infty\}}
 ^{\|\cdot\|_{K_\Phi}}.
\]
Then $\mathcal A_\varphi$ is a closed unital subalgebra of $C(K_\Phi)$
that separates points.
Define $\mathcal U:\mathcal A_\varphi\to\mathcal A_\varphi$ by
\[
 \mathcal Uh=h\circ\Phi|_{K_\Phi},\qquad h\in\mathcal A_\varphi.
\]
The identity $\widehat{C_\varphi f}=\widehat f\circ\Phi$ makes
$\mathcal U$ well defined. Since $\Phi(K_\Phi)=K_\Phi$, $\mathcal U$ is an
isometric unital algebra endomorphism.

For $\lambda\notin\sigma(C_\varphi)$, \eqref{ev:seminorm} and
the commutation of $(\lambda I-C_\varphi)^{-1}$ with $C_\varphi$ give
\[
 \|(\lambda I-C_\varphi)^{-1}f\|_{K_\Phi}
 \le \|(\lambda I-C_\varphi)^{-1}\|\|f\|_{K_\Phi}.
\]
Thus the resolvent $(\lambda I-C_\varphi)^{-1}$ induces a bounded operator on $\mathcal A_\varphi$,
which is exactly the inverse of $\lambda I-\mathcal U$. Consequently,
\[
 \sigma(\mathcal U)\subset\sigma(C_\varphi).
\]
Now if $\sigma(C_\varphi)\ne\overline\D$, then the isometry
$\mathcal U$ must be surjective; otherwise, since the spectrum of a
nonsurjective isometry is the closed unit disk, we would have
\[
 \sigma(\mathcal U)=\overline\D\not\subseteq\sigma(C_\varphi),
\]
contrary to the preceding inclusion.
This implies that $\Phi$ is injective on $K_\Phi$. Indeed, if
$\Phi(m_1)=\Phi(m_2)$ for $m_1,m_2\in K_\Phi$, then every function
in the range of $\mathcal U$ has equal values at $m_1$ and $m_2$.
Surjectivity of $\mathcal U$ and separation of points by
$\mathcal A_\varphi$ therefore imply $m_1=m_2$.
Since $K_\Phi$ is compact and Hausdorff, $\Phi|_{K_\Phi}$ is hence a
homeomorphism. Thus, we have proved the following proposition.

\begin{proposition}\label{ev:core}
Let $\varphi$ be an analytic self-map of $\D$.
If $\sigma(C_\varphi)\ne\overline\D$, then
$\Phi|_{K_\Phi}$ is a homeomorphism of $K_\Phi$ onto itself.
\end{proposition}

For $z,w\in\D$, let
\[
 \rho(z,w)=\left|\frac{z-w}{1-\overline w z}\right|
\]
denote their \emph{pseudohyperbolic distance}.

\begin{lemma}\label{lem:separation}
Let $\{x_j\}$ and $\{y_j\}$ be sequences in $\D$ with
$\inf_j\rho(x_j,y_j)>0$. Then there exists a strictly increasing
sequence of positive integers $\{j_k\}$ such that the weak-$*$ closures
of $\{x_{j_k}\}$ and $\{y_{j_k}\}$ in $\M$ are disjoint.
\end{lemma}
\begin{proof}
By passing to a common subsequence, we may assume
\[
 \max\left\{1-|x_{j+1}|^2,1-|y_{j+1}|^2\right\}
 \le\frac1{10}\min\left\{1-|x_j|^2,1-|y_j|^2\right\}.
\]
Then $\sum_j(1-|x_j|^2)<\infty$, so $\{x_j\}$ is a Blaschke sequence.
Let $B$ be the Blaschke product with zeros $\{x_j\}$. For $j\ne k$, we have
\begin{align*}
 1-\rho(y_j,x_k)^2
 &=\frac{(1-|y_j|^2)(1-|x_k|^2)}{|1-\overline{y_j}x_k|^2}\\
 &\le4\cdot\frac{\min\left\{1-|y_j|^2,1-|x_k|^2\right\}}
              {\max\left\{1-|y_j|^2,1-|x_k|^2\right\}}
 \le4\cdot10^{-|j-k|}.
\end{align*}
Thus, for every $j\ge1$,
\[
 \sum_{k\ne j}\bigl(1-\rho(y_j,x_k)^2\bigr)\le\frac89,
\]
and hence 
$$|B(y_j)|=\prod_k\rho(y_j,x_k)\ge\frac{\rho(x_j,y_j)}3.$$
Therefore, $|\widehat B|$ is bounded away from zero on the weak-$*$ closure
of $\{y_j\}$, whereas $\widehat B$ vanishes on the weak-$*$ closure of $\{x_j\}$.
So the two closures are disjoint.
\end{proof}

\begin{corollary}\label{ev:collapsed-pairs}
If there exist $x_n,y_n\in V_n$ for all $n\ge 1$ such that
\[
 \inf_n\rho(x_n,y_n)>0,
 \qquad \lim_n\rho(\varphi(x_n),\varphi(y_n))=0,
\]
then $\Phi|_{K_\Phi}$ is not injective, and hence
$\sigma(C_\varphi)=\overline\D$.
\end{corollary}
\begin{proof}
By Lemma~\ref{lem:separation} and compactness of $\M\times\M$,
we can pass to a common subnet such that
\[
 x_{n_\alpha}\to m,\qquad y_{n_\alpha}\to m',
\]
with $m\ne m'$. The definition of $K_\Phi$ shows that $m$ and $m'$ belong to $K_\Phi$.
By the Schwarz--Pick lemma, for every $f\in H^\infty$, we have
\[
 |f(\varphi(x_{n_\alpha}))-f(\varphi(y_{n_\alpha}))|
 \leq2\|f\|_\infty\rho(\varphi(x_{n_\alpha}),\varphi(y_{n_\alpha}))\to0.
\]
This means 
$$\widehat{f}(\Phi(m))=\widehat{f}(\Phi(m'))$$
for all $f\in H^\infty$. Hence $\Phi(m)=\Phi(m')$. Therefore, $\Phi$ is not injective on $K_\Phi$, and Proposition~\ref{ev:core} gives
$\sigma(C_\varphi)=\overline\D$.
\end{proof}

\par\bigskip
To pass from the injectivity of $\Phi$ on $K_\Phi$ to the eventual univalence of $\varphi$ on $V_n$, we need
the analytic structure of $\M$. The pseudohyperbolic distance on $\D$ extends to
$\M$: for $m_1,m_2\in\M$, their pseudohyperbolic distance is defined as
\[
 \rho(m_1,m_2)
 =\sup\{|m_2(f)|: f\in H^\infty, \|f\|_\infty=1,\ m_1(f)=0\}.
\]
By the Schwarz--Pick lemma, this agrees with the usual pseudohyperbolic
distance on $\D$. For each $m\in\M$, the set
\[
 P_m=\{m'\in\M:\rho(m,m')<1\}
\]
is called the \emph{Gleason part} of $m$.

Hoffman~\cite{Hoffman} described the analytic structure of Gleason parts.
More precisely, for each $a\in\D$, let
\[
 L_a(z)=\frac{a+z}{1+\overline a z}.
\]
Hoffman proved that the map
\[
 \D\longrightarrow\M^\D,\qquad a\longmapsto L_a,
\]
extends continuously to $\M$, where $\M^\D$ carries the product topology.
Thus, for each $m\in\M$, there is a map $$L_m:\D\to\M$$ such that
$f\circ L_{a_\alpha}\to\widehat f\circ L_m$ pointwise on $\D$ whenever
$\{a_\alpha\}$ is a net in $\D$ converging to $m$ and $f\in H^\infty$.
A normal-family argument makes this convergence locally uniform, so
$\widehat f\circ L_m$ is analytic for every $f\in H^\infty$.
The maps $L_m$ have the following properties.

\begin{lemma}[Hoffman~\cite{Hoffman}]
For each $m\in\M$, the map $L_m$ maps $\D$ onto $P_m$, with
$L_m(0)=m$, and is either injective or constant. Consequently, each
Gleason part is either an analytic disk or a singleton.
Moreover, $P_m$ is nontrivial if and only if $m$ belongs to the
weak-$*$ closure of an $H^\infty$-interpolating sequence in $\D$.
\end{lemma}

Let $$\mathcal G=\{m\in\M:P_m\ne\{m\}\}$$ be the union of the
nontrivial Gleason parts. For each $m\in\mathcal G$, the Hoffman parametrization $L_m$ determines the analytic structure on $P_m$. There always exists a function $b\in H^\infty$ such that 
\begin{equation}\label{zuobiao}
(\widehat b\circ L_m)'(0)\ne0.
\end{equation}
In fact, we may assume $m\in\mathcal G\backslash\D$. Then $m$ lies in the closure of an interpolating sequence $\{z_n\}$. Take $b$ to be the Blaschke product with zeros $\{z_n\}$. Then
\[
 \inf_n |(b\circ L_{z_n})'(0)|
 =\inf_n (1-|z_n|^2)|b'(z_n)|
 =\inf_n\prod_{k\ne n}\rho(z_n,z_k)>0
\]
by Carleson's interpolation theorem. Choose a subnet $\{z_{n_\alpha}\}$
converging to $m$ in the weak-$*$ topology. Since
$b\circ L_{z_{n_\alpha}}\to\widehat b\circ L_m$ locally uniformly on $\D$,
we have
\[
 |(\widehat b\circ L_m)'(0)|
 =\lim_\alpha |(b\circ L_{z_{n_\alpha}})'(0)|
 \ge\inf_n |(b\circ L_{z_n})'(0)|>0.
\]

For an analytic self-map $\varphi$ of $\D$,
define its complex hyperbolic derivative by
\[
 \varphi^\#(z)
 =\frac{(1-|z|^2)\varphi'(z)}{1-|\varphi(z)|^2},\qquad z\in\D.
\]
The Schwarz--Pick lemma gives $|\varphi^\#|\le1$. By Corollary~1 of~\cite{GhatageZheng2004}, $\varphi^\#$ has a unique continuous extension to $\mathcal G$. We use the same notation $\varphi^\#$ for this extension.

\begin{proposition}\label{ev:derivation}
Let $\varphi:\D\to\D$ be non-elliptic and suppose that
$\sigma(C_\varphi)\ne\overline\D$. Then
\[
 \varphi^\#(m)\ne0
\]
for all $m\in K_\Phi\cap\mathcal G$.
\end{proposition}
\begin{proof}
Fix $m\in K_\Phi\cap\mathcal G$, and put
$$\delta_m(f)=(\widehat f\circ L_m)'(0)$$
for $f\in H^\infty$. Then \eqref{zuobiao} gives $\delta_m(b)\ne0$, where $b$ is an interpolating Blaschke product whose zero set has $m$ in its closure.

Since $K_\Phi=\bigcap_{n\ge0}\overline{V_n}^{\,w^*}$, there is a net
$\{a_\alpha\}$ converging to $m$ with $a_\alpha\in V_{n_\alpha}$. Since $\varphi$ has its Denjoy--Wolff point on the boundary, no $V_n$ is relatively compact in $\D$. Thus $L_{a_\alpha}^{-1}(V_{n_\alpha})$ is connected, contains $0$,
and is not relatively compact in $\D$. Let $X_\alpha$ be the connected component of $L_{a_\alpha}^{-1}(V_{n_\alpha})\cap\frac12\overline{\D}$ containing $0$, and
define
\[
 X=\bigcap_\alpha
 \overline{\bigcup_{\beta\ge\alpha}X_\beta}.
\]
Then $X$ is compact and connected and contains $0$. Moreover, since each $X_\alpha$ meets the circle $|z|=1/2$, so does $X$. In particular, $X$ is not a singleton.

For each $z\in X$, after passing to a subnet, we can choose
$z_\alpha\in X_\alpha$ such that $z_\alpha\to z$.
Hoffman's theorem and locally uniform convergence give
\[
 L_{a_\alpha}(z_\alpha)\to L_m(z).
\]
Since $L_{a_\alpha}(z_\alpha)\in V_{n_\alpha}$, we obtain $L_m(z)\in K_\Phi$. Thus, $L_m(X)\subset K_\Phi$.

Let $U$ be the component of $\widehat{\C}\setminus X$
containing $\infty$. And let
\[
 \chi:U\to\widehat{\C}\setminus\overline{\D}
\]
be a conformal map with $\chi(\infty)=\infty$.
Then $G=\log|\chi|$ is harmonic on $U\backslash\{\infty\}$ and extends continuously by zero to
$\C\setminus U$. Choose $1/2<s<1$ and divide $G$ by
$\min_{|z|=s}G(z)>0$. Then we get a continuous function $\widetilde{G}$ that is zero on $X$, harmonic on $\C\setminus X$, and at least $1$ on $|z|=s$.

Now for $f\in H^\infty$ such that $\|f\|_\infty\le1$ and $\widehat f$ is not identically zero on $K_\Phi$, define the function
\[
 H(z)=\log\frac{|\widehat f\circ L_m(z)|}{\|f\|_{K_\Phi}}
 -\widetilde{G}(z)\log\frac{1}{\|f\|_{K_\Phi}}.
\]
Then $H$ is subharmonic on $s\D\setminus X$. Notice that $H$ is nonpositive on $X\cup\partial(s\D)$, so the maximum principle gives $H(z)\le0$ for all $z\in s\D$. Equivalently,
\[
 |\widehat f\circ L_m(z)|\le\|f\|_{K_\Phi}^{1-\widetilde{G}(z)}
\]
for all $z\in s\D$. Since $\widetilde{G}(0)=0$, for any $\epsilon>0$ we can choose $r_\epsilon\in(0,s)$ such that
$\widetilde{G}\le\epsilon$ on $r_\epsilon\overline{\D}$.
Then Cauchy's estimate at $0$ proves that, for every $0<\epsilon<1$, 
\begin{align}\label{daoshuguji}
 |\delta_m(f)|\le \frac{1}{r_\epsilon}\|f\|_{K_\Phi}^{1-\epsilon}. 
\end{align}
Note that if $\|f\|_{K_\Phi}=0$, then $\widehat{f}\circ L_m$ vanishes identically on $X$. Thus the identity theorem gives~\eqref{daoshuguji}. Therefore, \eqref{daoshuguji} holds for all $f\in H^\infty$ with $\|f\|_\infty\le1$.

Suppose now that $\varphi^\#(m)=0$. Then for a net $a_\alpha\to m$ and every $f\in H^\infty$, we have
\begin{align*}
\delta_m C_\varphi(f)&=\lim_{\alpha}\left(f\circ\varphi\circ L_{a_\alpha}\right)'(0)\\
&=\lim_{\alpha}(1-|\varphi(a_\alpha)|^2)f'(\varphi(a_\alpha))\cdot\varphi^\#(a_\alpha)=0.
\end{align*} 
The last equality follows from the fact that every $H^\infty$ function belongs to the Bloch space, so that
$$\sup_\alpha(1-|\varphi(a_\alpha)|^2)|f'(\varphi(a_\alpha))|<\infty.$$
Therefore, we have $\delta_m C_\varphi=0$. Choose $\lambda\in\D\backslash\sigma(C_\varphi)$. Let
\[
 r(z)=\lambda\frac{1-\overline\lambda z}{\lambda-z},
\]
and
$$S=r(C_\varphi)=\lambda(I-\overline\lambda C_\varphi)(\lambda I-C_\varphi)^{-1}.$$
Since $\delta_m C_\varphi=0$, we have $\delta_m S=\delta_m$ and hence
\begin{align}\label{zuiduan}
\delta_m(S^jb)=\delta_m(b)\ne0
\end{align}
for every $j\ge0$. On the other hand, by the argument preceding Proposition~\ref{ev:core}, $\mathcal U$ is
a surjective isometry, so $\sigma(\mathcal U)\subset\partial\D$.
Then the rational spectral mapping theorem shows
that the spectral radius of $r(\mathcal U)$ is $|\lambda|<1$.
So for any fixed $\theta\in(|\lambda|,1)$, there exists a constant $C>1$ such that
$$\|S^jb\|_{K_\Phi}=\|r(\mathcal U)^j\widehat{b}|_{K_\Phi}\|_{K_\Phi}\le C\theta^j\|b\|_{K_\Phi} $$ 
for all $j\ge0$.
Choose $0<\epsilon<1$ so small that
$\|S\|^\epsilon\theta^{1-\epsilon}<1$. Applying \eqref{daoshuguji} then gives
\[
 |\delta_m(S^jb)|
 \le \frac{C^{1-\epsilon}}{r_\epsilon}\|b\|_{K_\Phi}^{1-\epsilon}
      (\|S\|^\epsilon\theta^{1-\epsilon})^j\to0,
\]
contradicting~\eqref{zuiduan}.
\end{proof}

We can now prove the main result of this section.

\begin{theorem}
\label{ev:eventual}
Let $\varphi:\D\to\D$ be non-elliptic. Suppose that
$\sigma(C_\varphi)\ne\overline\D$. Then $\varphi$ is univalent
on $V_N$ for some $N\ge0$.
\end{theorem}
\begin{proof}
We first show that $|\varphi^\#|\ge c>0$ on some $V_N$.
Otherwise, choose $z_n\in V_n$ with $\varphi^\#(z_n)\to0$. By passing to a subsequence, we may assume that 
\[
 1-|z_{n+1}|^2\le\frac1{10}(1-|z_n|^2).
\]
Then a calculation similar to that in the proof of Lemma~\ref{lem:separation} shows that
$$\inf_j\prod_{k\ne j}\rho(z_j,z_k)\ge1/3,$$
so the sequence is $H^\infty$-interpolating. Let $m$ be a weak-$*$ cluster point of the sequence $\{z_n\}$. Then $m\in K_\Phi\cap\mathcal G$. Since $\varphi^\#(z_n)\to0$, one has $\varphi^\#(m)=0$, contradicting Proposition~\ref{ev:derivation}.

Now assume that $\varphi$ is not univalent on any $V_n$.
Then for each $n\ge N$, choose distinct points $a_n,b_n\in V_n$
such that $\varphi(a_n)=\varphi(b_n)$. For each $a\in\D$, let
\[
 \phi_a(z)=\frac{a-z}{1-\overline a z}
\]
be the involutive automorphism of $\D$ interchanging $0$ and $a$.
For $n\ge N$, put
\[
 g=\phi_{\varphi(a_n)}\circ\varphi\circ\phi_{a_n},
\]
and let $v=\phi_{a_n}(b_n)$. Then $g$ is an analytic self-map of $\D$ satisfying
\[
 g(0)=g(v)=0.
\]
Moreover,
\[
 g'(0)
 =\phi_{\varphi(a_n)}'(\varphi(a_n))
  \varphi'(a_n)\phi_{a_n}'(0)=\varphi^\#(a_n).
\]
By Schwarz's lemma, the function
\[
 h(z)=\frac{g(z)}{z},\qquad h(0)=g'(0),
\]
is an analytic self-map of $\D$. The Schwarz--Pick lemma gives
\begin{align*}
\rho(a_n,b_n)=|v|
\ge\rho(h(0),h(v))
=|g'(0)|
= |\varphi^\#(a_n)|.
\end{align*}
Consequently, for every $n\ge N$, we have
\[
 \rho(a_n,b_n)\ge|\varphi^\#(a_n)|\ge c,
 \qquad
 \rho(\varphi(a_n),\varphi(b_n))=0.
\]
Then Corollary~\ref{ev:collapsed-pairs} shows that $\sigma(C_\varphi)=\overline\D$, which is a contradiction.
\end{proof}

\section{Translation operators on plane domains}
\label{sec:translation}

The aim of this section is to study the spectra of composition
operators induced by univalent non-elliptic analytic self-maps.
The iteration models recalled in Section~\ref{sec:models} conjugate
such maps to translation by $1$. We therefore study translation operators on plane domains directly.

First recall that a bounded operator $S$ on a complex Banach space
is called a \emph{Ritt operator} if $\sigma(S)\subset\overline\D$ and
\[
 \sup_{|\lambda|>1}|\lambda-1|\,\|(\lambda I-S)^{-1}\|<\infty.
\]
Equivalently, $S$ satisfies
\[
 \sup_{n\ge0}\|S^n\|<\infty,
 \qquad \sup_{n\ge1}n\|S^{n+1}-S^n\|<\infty.
\]
See, for example, Badea and Seifert~\cite[Section~2]{BadeaSeifert}.

For a domain $\Omega\subsetneq\C$ with $\Omega+1\subset\Omega$,
let $Q_\Omega$ be the translation operator on $H^\infty(\Omega)$ defined by
\[
 Q_\Omega f(w)=f(w+1),\qquad f\in H^\infty(\Omega).
\]
Put
\[
 \delta_n=\inf_{w\in\Omega+n}\dist(w,\C\setminus\Omega)
\]
 for $n\ge0$.

\begin{theorem}
\label{thm:translation-dichotomy}
Let $\Omega\subsetneq\C$ be a simply connected domain with
$\Omega+1\subsetneq\Omega$.
The following conditions are equivalent:
\begin{enumerate}[label=\textup{(\roman*)},ref=\textup{(\roman*)}]
 \item $\sigma(Q_\Omega)\ne\overline\D$;
 \item $\delta_N>0$ for some integer $N\ge1$;
 \item $Q_\Omega$ is a Ritt operator.
\end{enumerate}
\end{theorem}

The rest of this section is devoted to the proof of
Theorem~\ref{thm:translation-dichotomy}.

\begin{lemma}
\label{tr:clearance-estimate}
Let $\Omega\subsetneq\C$ be a domain with $\Omega+1\subset\Omega$.
If $\delta_N>0$ for some integer $N\ge1$, then
\[
 \delta_n\ge\left(\frac nN-1\right)\delta_N
\]
for $n\ge N$.
\end{lemma}

\begin{proof}
We first show that
\[
 \delta_{m+n}\ge\delta_m+\delta_n
\]
for $m,n\ge0$. If either term on the right-hand side is zero, the
inequality is immediate. Otherwise, for $w\in\Omega+m+n$,
$0<s<\delta_m$ and $0<t<\delta_n$, we have
\[
 w+s\D\subset\Omega+n,
\]
and hence
\[
 w+(s+t)\D=w+s\D+t\D\subset\Omega.
\]
This gives the inequality.

Now for $n\ge N$, choose an
integer $k\ge1$ such that
$kN\le n<(k+1)N$. Then
\[
 \delta_n\ge k\delta_N\ge\left(\frac nN-1\right)\delta_N.
\]
\end{proof}

Under the hypotheses of Theorem~\ref{thm:translation-dichotomy},
$Q_\Omega$ is not invertible, so we always have $0\in\sigma(Q_\Omega)$. Put
\[
 S=\bigcup_{n\ge0}(\Omega-n).
\]
Then $S+1=S$. 

\begin{remark}\label{remark1}
Suppose that $\sigma(Q_\Omega)\ne\overline\D$. If $S\setminus\Omega$ had empty interior, then $\Omega$ would be dense
in $S$, and hence $\Omega+1$ would be dense in $\Omega$.
Thus $Q_\Omega$ would be a non-invertible isometry, which means that $\sigma(Q_\Omega)=\overline\D$, a contradiction.
Consequently, $S\setminus\overline\Omega\ne\varnothing$ whenever $\sigma(Q_\Omega)\ne\overline\D$.
\end{remark}

The discussion in this section and in Section~\ref{sec:classification}
will rely on the following functions. First, for $\lambda\in\D$, define
\begin{equation}\label{tr:K-definition}
 K_\lambda(w)=\sum_{j=1}^{\infty}\frac{\lambda^{j-1}}{w-j}.
\end{equation}
This series converges locally uniformly away from the positive integers,
with residue $\lambda^{j-1}$ at $j$ for $j\ge1$. It satisfies the equation
\[
 K_\lambda(w+1)-\lambda K_\lambda(w)=\frac1w.
\]
For $\lambda\in\D\setminus\sigma(Q_\Omega)$ and
$a\in\C\setminus\overline\Omega$, define
\begin{equation}\label{tr:g-definition}
 g_{a,\lambda}(w)=(Q_\Omega-\lambda I)^{-1}
                 \left(\frac{1}{w-a}\right).
\end{equation}
Then $g_{a,\lambda}\in H^\infty(\Omega)$ and
\[
 g_{a,\lambda}(w+1)-\lambda g_{a,\lambda}(w)=\frac{1}{w-a}.
\]
Finally, we set
\begin{equation}\label{tr:h-definition}
 h_{a,\lambda}(w)=\frac{\lambda}{2\pi i}
       (1-\operatorname{e}^{2\pi i(w-a)})
       \bigl(g_{a,\lambda}(w)-K_\lambda(w-a)\bigr).
\end{equation}

\begin{lemma}\label{tr:continuation}
Let $\lambda\in\D\setminus\sigma(Q_\Omega)$ and $a\in S\setminus\overline\Omega$. Then $h_{a,\lambda}$ extends holomorphically to $S$ with
\begin{align}\label{tezheng}
h_{a,\lambda}(w+1)=\lambda h_{a,\lambda}(w)    
\end{align}
for $w\in S$, and there exists a constant $C_{a,\lambda}>0$ such that
\begin{equation}\label{tr:normalized-bound}
 |h_{a,\lambda}(w)|\le C_{a,\lambda}
 (1+|\operatorname{e}^{2\pi i(w-a)}|)
\end{equation}
for $w\in\Omega$.
\end{lemma}

\begin{proof}
The factor $1-\operatorname{e}^{2\pi i(w-a)}$ in~\eqref{tr:h-definition}
cancels the poles of $K_\lambda(w-a)$ in $\Omega$, so $h_{a,\lambda}$ is holomorphic on $\Omega$. The difference equations for $g_{a,\lambda}$ and $K_\lambda$ give the equation \eqref{tezheng} on $\Omega$. Thus, for any $w\in S$, we can define
\[
 h_{a,\lambda}(w)=\lambda^{-n}h_{a,\lambda}(w+n),
\]
where $n$ is sufficiently large so that $w+n\in\Omega$. This definition
is independent of the choice of $n\ge0$ and defines a holomorphic
extension of $h_{a,\lambda}$ to $S$.

For every integer $k$,
\[
 \left|\frac{1-\operatorname{e}^{2\pi iz}}{z-k}\right|
 =\left|-2\pi i\int_0^1\operatorname{e}^{2\pi it(z-k)}\,dt\right|
 \le2\pi\max\{1,|\operatorname{e}^{2\pi iz}|\}.
\]
Applying this estimate term by term in~\eqref{tr:K-definition} with
$z=w-a$ gives~\eqref{tr:normalized-bound} with
\[
 C_{a,\lambda}=\frac{|\lambda|}{2\pi}
 \left(\|g_{a,\lambda}\|_\infty+\frac{2\pi}{1-|\lambda|}\right).
\]
\end{proof}

\begin{proposition}\label{tr:plane}
Suppose $\sigma(Q_\Omega)\ne\overline\D$. Then $S=\C$, and for every
compact set $K\subset\C$,
\begin{equation}\label{tr:escape}
 (\Omega+n)\cap K=\varnothing
\end{equation}
for all sufficiently large $n$.
\end{proposition}
\begin{proof}
According to Remark \ref{remark1}, we can fix
$a\in S\setminus\overline\Omega$ and
$\lambda\in\D\setminus\sigma(Q_\Omega)$.
Suppose that $S\ne\C$. As an increasing union of simply connected
domains, $S$ is simply connected. By the Riemann mapping theorem
and the iteration model of the fixed-point-free automorphism
$w\mapsto w+1$ of $S$, we may assume that $S$ is either a
half-plane or a horizontal strip.

In either case we can choose $\iota\in\{-1,1\}$ such that
$\operatorname{e}^{2\pi i\iota w}$ is bounded on $\Omega$. Then the function
\[
 v(w)=\operatorname{e}^{(\iota-1)\pi i(w-a)}
 h_{a,\lambda}(w)
\]
is holomorphic on $S$.

Since $\iota\in\{-1,1\}$, by~\eqref{tezheng} we have
\[
 v(w+1)=\lambda v(w).
\]
Moreover, by~\eqref{tr:normalized-bound},
\[
 |v(w)|
 \le C_{a,\lambda}
 \left(1+|\operatorname{e}^{2\pi i\iota(w-a)}|\right)
\]
for all $w\in\Omega$. Thus $v\in H^\infty(\Omega)$.

Since $a\in S$, we can choose an integer $k\ge1$ such that
$a+k\in\Omega$. By~\eqref{tr:h-definition} and the fact that
the residue of $K_\lambda$ at $k$ is $\lambda^{k-1}$, we have
\[
 h_{a,\lambda}(a+k)=\lambda^k\ne0,
\]
so $v$ is a nonzero eigenfunction of $Q_\Omega$
corresponding to $\lambda$, contradicting
$\lambda\notin\sigma(Q_\Omega)$. Hence $S=\C$.

Now let $K\subset\C$
be a compact set. Note that $h_{a,\lambda}$ is entire since $S=\C$, and
$h_{a,\lambda}(a)=1$. Then we can choose $R>0$ such that
$K\subset B(0,R)$ and $h_{a,\lambda}$ has no zeros
on $|w|=R$. For $w\in\Omega+n$, by Lemma~\ref{tr:continuation} we have
\[
 |h_{a,\lambda}(w)|
 =|\lambda|^n|h_{a,\lambda}(w-n)|
 \le C_{a,\lambda}|\lambda|^n
 (1+|\operatorname{e}^{2\pi i(w-a)}|).
\]
The right-hand side tends uniformly to zero as $n\to\infty$ on $|w|=R$,
whereas $|h_{a,\lambda}|$ has a positive minimum on $|w|=R$. This means that
$\Omega+n$ eventually misses the circle $|w|=R$. Since $\Omega+n$ is connected and unbounded, we must have~\eqref{tr:escape}.
\end{proof}

\begin{lemma}\label{tr:monomial}
Suppose $\sigma(Q_\Omega)\ne\overline\D$. Then for each
$\lambda\in\D\setminus\sigma(Q_\Omega)$ there exists
$\nu\in\C$ with $\operatorname{e}^\nu=\lambda$ such that for each $a\in\C\setminus\overline\Omega$, 
\[
 h_{a,\lambda}(w)=\operatorname{e}^{\nu(w-a)}
\]
for $w\in\C$.
\end{lemma}
\begin{proof}
By Proposition~\ref{tr:plane}, $S=\C$. We first show that for each $\mu\in\D\setminus\sigma(Q_\Omega)$,
every nonzero entire function $u$ satisfying $u(w+1)=\mu u(w)$ and
a bound of the form~\eqref{tr:normalized-bound} on $\Omega$ is zero-free.
Otherwise, if $u(b)=0$ for some $b\in\C$, then $u$ vanishes on $b+\mathbb Z$. Hence
\[
 v(w)=\frac{u(w)}{\operatorname{e}^{2\pi i(w-b)}-1}
\]
is entire and satisfies $v(w+1)=\mu v(w)$. Fix $0<r<1/2$. Outside the set $\cup_{j\in\mathbb Z}B(b+j,r)$
we have
\[
 |\operatorname{e}^{2\pi i(w-b)}-1|
 \ge c_r\bigl(1+|\operatorname{e}^{2\pi i(w-b)}|\bigr)
\]
for some constant $c_r>0$. On the other hand, by the weighted bound on $u$, there exists
a constant $C>0$ such that
\[
 |u(w)|\le C\bigl(1+|\operatorname{e}^{2\pi i(w-b)}|\bigr),
 \qquad w\in\Omega.
\]
Thus $|v(w)|\le C/c_r$ on $\Omega\backslash\cup_{j\in\mathbb Z}B(b+j,r)$. By~\eqref{tr:escape}, the integers $j$
for which $\Omega$ meets $B(b+j,r)$ are bounded below.
Since $v(\zeta+j)=\mu^jv(\zeta)$ for $\zeta\in\overline B(b,r)$,
$v$ is bounded on the whole of $\Omega$ as well.
Now $\mu\notin\sigma(Q_\Omega)$ forces $v=0$ on $\Omega$,
a contradiction. In particular, $h_{a,\mu}$ is zero-free.

Choose a disk $W$ centered at $\lambda$ and contained in
$\D\setminus\sigma(Q_\Omega)$. For $\mu\in W$, put
\[
 A(w)=\mu\partial_\mu g_{a,\mu}(w)
       -(w-a-1)g_{a,\mu}(w)+\frac1{1-\mu}.
\]
Differentiating the difference equation for $g_{a,\mu}$ gives
$A(w+1)=\mu A(w)$. Since $g_{a,\mu}$ depends holomorphically on $\mu$
in $H^\infty(\Omega)$, we have
$\partial_\mu g_{a,\mu}\in H^\infty(\Omega)$ and hence
$A(w)=O(1+|w-a|)$ on $\Omega$.

By~\eqref{tr:escape}, we have
\[
 \dist(a-j,\Omega)=\dist(a,\Omega+j)\to\infty
\]
as $j\to\infty$. Thus we can choose $p\in\C\setminus\overline\Omega$
such that
\[
 \dist(p,\Omega)>|\mu|\|(Q_\Omega-\mu I)^{-1}\|.
\]
By the growth estimate for $A$, we have
\[
 \frac{A(w)}{w-p}\in H^\infty(\Omega).
\]
Since $A(w+1)=\mu A(w)$, we obtain
\[
 (Q_\Omega-\mu I)\left(\frac{A(w)}{w-p}\right)
 =\frac{-\mu A(w)}{(w+1-p)(w-p)}.
\]
Consequently,
\[
 \left\|\frac{A(w)}{w-p}\right\|_\infty
 \le
 \frac{|\mu|\|(Q_\Omega-\mu I)^{-1}\|}
      {\dist(p,\Omega)}
 \left\|\frac{A(w)}{w-p}\right\|_\infty.
\]
By the choice of $p$, this implies $A=0$, or
\begin{align}\label{wei1}
\mu\partial_\mu g_{a,\mu}(w)=(w-a-1)g_{a,\mu}(w)-\frac1{1-\mu}.
\end{align}
On the other hand, a direct calculation using~\eqref{tr:K-definition} gives
\begin{align}\label{wei2}
 \mu\partial_\mu K_\mu(w-a)=(w-a-1)K_\mu(w-a)-\frac1{1-\mu}.
\end{align}
Combining~\eqref{wei1} and~\eqref{wei2}, we obtain
$$\mu\partial_\mu h_{a,\mu}(w)=(w-a)h_{a,\mu}(w)$$
on $\Omega$.

For $|\xi|$ sufficiently small, we have
$\lambda\operatorname{e}^\xi\in W$.
By the chain rule,
\[
 \frac{\partial}{\partial\xi}
 h_{a,\lambda\operatorname{e}^\xi}(w)
 =(w-a)h_{a,\lambda\operatorname{e}^\xi}(w).
\]
Integration in $\xi$ and analytic continuation in $w$ give
\begin{equation}\label{tr:normalized-parameter}
 h_{a,\lambda\operatorname{e}^\xi}(w)
 =\operatorname{e}^{\xi(w-a)}h_{a,\lambda}(w)
\end{equation}
for all sufficiently small $\xi\in\C$ and all $w\in\C$.

Write $h_{a,\lambda}=\operatorname{e}^\ell$ with $\ell$ entire
and $\ell(a)=0$. Since the exponential of
$\ell(w+1)-\ell(w)$ is constant, we have
\[
 \ell(w+1)-\ell(w)=\ell(a+1).
\]
Put $\nu=\ell(a+1)$. Then $\operatorname{e}^\nu=\lambda$.
For $0<t<1$ sufficiently close to $1$, put
\[
 \mu=\operatorname{e}^{t\nu}
 =\lambda\operatorname{e}^{(t-1)\nu}.
\]

The difference $\operatorname{e}^{t\ell}-h_{a,\mu}$ satisfies the equation
\[
 \operatorname{e}^{t\ell(w+1)}-h_{a,\mu}(w+1)
 =\mu\bigl(\operatorname{e}^{t\ell(w)}-h_{a,\mu}(w)\bigr)
\]
for $w\in\C$, and also satisfies an estimate of the
form~\eqref{tr:normalized-bound}:
\[
 \left|\operatorname{e}^{t\ell(w)}-h_{a,\mu}(w)\right|
 \le (C_{a,\lambda}^t+C_{a,\mu})
 \left(1+|\operatorname{e}^{2\pi i(w-a)}|\right)
\]
for $w\in\Omega$. Since this difference vanishes at $a$, by the
zero-free property proved above, it must vanish identically.
Thus, by~\eqref{tr:normalized-parameter}, we have
\[
 \operatorname{e}^{t\ell(w)}
 =h_{a,\mu}(w)
 =\operatorname{e}^{(t-1)\nu(w-a)}
  \operatorname{e}^{\ell(w)}.
\]
Since $\ell(a)=0$, this gives
$\ell(w)=\nu(w-a)$. Thus
\[
 h_{a,\lambda}(w)=\operatorname{e}^{\nu(w-a)}.
\]
The same argument is also available for any other point $a'\in\C\setminus\overline\Omega$.
\end{proof}

\vspace{\baselineskip}

\begin{proof}[Proof of Theorem~\ref{thm:translation-dichotomy}]
Suppose \textup{(i)} holds. By Remark~\ref{remark1}, we may fix $a\in S\setminus\overline\Omega$ and
$\lambda\in\D\setminus\sigma(Q_\Omega)$.
Choose $N\ge1$ so that
\[
 |\lambda|^{N+1}\|(Q_\Omega-\lambda I)^{-1}\|\le\frac1{16}.
\]
We show that $\delta_N>0$. Otherwise, there are points $w_0\in\Omega+N$
with $d=\dist(w_0,\C\setminus\Omega)$ arbitrarily small.
Take $0<d<1/16$ and choose $b\in\C\setminus\Omega$ with $|w_0-b|=d$.

Fill the bounded complementary components of the component of
$(\C\setminus\Omega)\cap\overline B(b,d)$ containing $b$, and denote
the resulting compact connected set by $K$.
Since $\widehat\C\setminus\Omega$ is connected and contains $\infty$,
the component just chosen meets $\partial B(b,d)$.
Thus there is $c\in K$ with $|c-b|=d$.
Since $\Omega$ is connected and unbounded,
$K\subset(\C\setminus\Omega)\cap\overline B(b,d)$ and
$\C\setminus K$ is connected.
Let $f:\widehat\C\setminus K\to\D$ be conformal with $f(\infty)=0$,
and put
\[
 G(z)=\frac1{f^{-1}(z)-b},
\]
with the removable value $G(0)=0$.
Then $G$ is univalent on $\D$ and omits $1/(c-b)$.
Koebe's quarter theorem~\cite{Duren} therefore gives
\[
 \frac{|G'(0)|}{4}\le\left|\frac1{c-b}\right|=\frac1d,
 \qquad\text{hence}\qquad |G'(0)|\le\frac4d.
\]
Applying the growth theorem to $G/G'(0)$ at $f(w_0)$, we obtain
\[
 \frac1d
 =|G(f(w_0))|
 \le |G'(0)|\frac{|f(w_0)|}{(1-|f(w_0)|)^2}
 \le\frac4d\frac{|f(w_0)|}{(1-|f(w_0)|)^2}.
\]
Thus $|f(w_0)|\ge3-2\sqrt2>1/8$.

By Lemma~\ref{tr:monomial}, $h_{a,\lambda}(w)=\operatorname{e}^{\nu(w-a)}$
for some $\nu$ with $\operatorname{e}^\nu=\lambda$.
Solving~\eqref{tr:h-definition} for $g_{a,\lambda}$ gives its
meromorphic continuation to $\C$,
\[
 g_{a,\lambda}(w)=K_\lambda(w-a)+\frac{2\pi i}{\lambda}
                    \frac{h_{a,\lambda}(w)}{1-\operatorname{e}^{2\pi i(w-a)}}.
\]
Since $h_{a,\lambda}(a+k)=\lambda^k$ for all $k\in\mathbb Z$,
the residues cancel at $a+k$ for $k\ge1$. The only poles are
$a-j$, $j\ge0$, all simple with residues $-\lambda^{-j-1}$.

Put $F=(Q_\Omega-\lambda I)^{-1}f$.
We claim that
\[
 F(w)=\frac1{2\pi i}\int_{\Gamma_w}
 f(\xi)g_{a,\lambda}(a+w-\xi)\,d\xi,\qquad w\in\Omega,
\]
where $\Gamma_w\subset\overline B(b,2d)\setminus K$ is a finite smooth cycle
avoiding all $w+j$, $j\ge0$, with winding number one on $K$ and zero
at these points. Such contours exist because $\C\setminus K$ is connected
and only finitely many of the points $w+j\in\Omega$ lie in $\overline B(b,2d)$.
The poles of $g_{a,\lambda}(a+w-\xi)$ as a function of $\xi$ are exactly
the points $w+j$, $j\ge0$. Cauchy's theorem makes the integral independent
of the contour and holomorphic in $w$. With a common contour for $w$
and $w+1$, the kernel difference equation and the exterior Cauchy formula
show that the integral satisfies the same difference equation as $F$.

To verify boundedness, first suppose that $w$ lies outside the disks
$B(b-j,3d)$, $j\ge0$. We may use the fixed circle
$\Gamma=\{|\xi-b|=2d\}$. The identity
$h_{a,\lambda}(a+w-\xi)=\operatorname{e}^{\nu(a-\xi)}h_{a,\lambda}(w)$
and~\eqref{tr:normalized-bound} give
\[
 |h_{a,\lambda}(a+w-\xi)|\le C(1+|\operatorname{e}^{2\pi i(w-\xi)}|),
 \qquad w\in\Omega,\quad\xi\in\Gamma.
\]
If $s=w-\xi$ satisfies $\dist(s,\mathbb Z)\ge d$, then
\[
 |K_\lambda(s)|\le\frac1{(1-|\lambda|)d},\qquad
 |1-\operatorname{e}^{2\pi is}|\ge c_d(1+|\operatorname{e}^{2\pi is}|),
\]
so the continuation formula bounds $g_{a,\lambda}(a+s)$.
Near the positive integers,
$h_{a,\lambda}(a+n+\zeta)=\lambda^n\operatorname{e}^{\nu\zeta}$
and the series for $K_\lambda$ bound $g_{a,\lambda}(a+s)$ uniformly on
$|s-n|=1/4$, $n\ge1$. The maximum principle gives the same bound
inside these circles. Since $\dist(w-\xi,\{0,-1,-2,\ldots\})\ge d$
for $\xi\in\Gamma$, these estimates bound the integral outside the disks.

Applying~\eqref{tr:escape} to $\overline B(b,3d)$ shows that only
finitely many of these disks meet $\Omega$.
On such a disk, subtract the principal part $-\lambda^{-j-1}/(s+j)$
of $g_{a,\lambda}(a+s)$ at $s=-j$.
The remainder is holomorphic on $|s+j|<1/2$, and
$|w-\xi+j|\le5d<1/2$ for $\xi\in\Gamma$.
Contour deformation and the exterior Cauchy formula therefore express
the integral as $-\lambda^{-j-1}f(w+j)$ plus a bounded term.
Since $|f(w+j)|\le1$ and only finitely many $j$ occur, the integral
belongs to $H^\infty(\Omega)$. Resolvent uniqueness proves the claim.

The circle $\Gamma$ is admissible at $w_0+1$, so
\[
 |F(w_0+1)|\le2d\sup_{|\zeta-1|\le1/2}|g_{a,\lambda}(a+\zeta)|.
\]
For $1\le\ell\le N$, the exterior Cauchy formula also gives
\[
 |f(w_0-\ell)|\le\frac{2d}{\ell-3d}\le4d.
\]
Iterating $(Q_\Omega-\lambda I)F=f$ from $w_0-N$ to $w_0$, and using
$\|F\|_\infty\le\|(Q_\Omega-\lambda I)^{-1}\|$, we obtain
\[
 \frac18<|f(w_0)|
 \le |\lambda|^{N+1}\|F\|_\infty+|F(w_0+1)|
       +\sum_{\ell=1}^{N}|\lambda|^\ell|f(w_0-\ell)|
 \le\frac1{16}+O(d),
\]
where the implied constant depends only on $\Omega$, $a$ and $\lambda$.
This is impossible for arbitrarily small $d$. Hence $\delta_N>0$,
proving \textup{(i)}$\Rightarrow$\textup{(ii)}.

Now assume \textup{(ii)}. Lemma~\ref{tr:clearance-estimate} gives
$\delta_n\ge(n/N-1)\delta_N$ for $n\ge N$.
Every point of the segment from $w+n$ to $w+n+1$, $w\in\Omega$,
is at distance at least $\delta_n-1$ from $\C\setminus\Omega$.
For all sufficiently large $n$, integration of Cauchy's derivative
estimate along this segment yields
\[
 \|Q_\Omega^{n+1}-Q_\Omega^n\|
 \le\frac1{\delta_n-1}
 \le\frac1{(n/N-1)\delta_N-1}=O(n^{-1}).
\]
Thus \textup{(ii)} implies \textup{(iii)}.

Finally, for any contraction $S$ with $-1\in\sigma(S)$,
polynomial spectral mapping gives
\begin{equation}\label{tr:minus-one}
 2=|(-1)^{n+1}-(-1)^n|
 \le\|S^{n+1}-S^n\|\le2\qquad(n\ge0).
\end{equation}
If $Q_\Omega$ is Ritt, then $\|Q_\Omega^{n+1}-Q_\Omega^n\|\to0$, so
$-1\notin\sigma(Q_\Omega)$. This proves
\textup{(iii)}$\Rightarrow$\textup{(i)}.
\end{proof}

\section{Iteration models and spectra}\label{sec:models}

In this section we transfer the translation criterion of
Section~\ref{sec:translation} to the disk through Cowen's iteration
model. Our ultimate goal in this section is to prove Theorem~\ref{thm:dichotomy},
which directly includes Theorem~\ref{thm:disk-core}.

Recall that a \emph{fundamental set} for a holomorphic self-map
$\varphi:\D\to\D$ is a simply connected subdomain $V\subset\D$
such that $\varphi(V)\subset V$ and for every compact $K\subset\D$, there is a positive integer $n=n(K)$ so that $\varphi_n(K)\subset V$. The following iteration model of $\varphi$, which can be found as Theorem 2.53 in~\cite{CowenMacCluer}, normalizes $\varphi$ to a translation by $1$.

\begin{lemma}\label{mdl:abel}
Let $\varphi:\D\to\D$ be holomorphic with no fixed point in $\D$.
There are a fundamental set $V$ for $\varphi$, a domain $\Sigma$
equal to $\C$, a horizontal half-plane, or a
horizontal strip, and a holomorphic map $h:\D\to\Sigma$ such that $\varphi$ and $h$ are univalent on $V$,
\[
 \bigcup_{n\ge0}(h(V)-n)=\Sigma,
\]
and
\[
 h\circ\varphi(z)=h(z)+1,\qquad z\in\D.
\]

If $\varphi$ is univalent on $\D$, then $h$ is univalent on $\D$.
\end{lemma}

Continuing the discussion in Section~\ref{sec:eventual}, we now show that
if $\varphi$ is univalent on some iterate image $V_n$, then there is
a fundamental set containing an entire iterate image.

\begin{lemma}
\label{mdl:hull}
Let $\varphi:\D\to\D$ be nonconstant and holomorphic. Suppose that
$\varphi$ is univalent on $V_N=\varphi_N(\D)$ for some $N\ge0$.
Then filling the bounded complementary components of $V_N$ gives a
fundamental set $U$ for $\varphi$ such that $\varphi|_U$ is univalent.

If $\varphi$ is not an automorphism of $\D$, then $\varphi|_U$
is not an automorphism of $U$.
\end{lemma}

\begin{proof}
Let $S$ be the unbounded component of $\C\setminus V_N$, so
$U=\C\setminus S$. Take a smooth exhaustion of $V_N$ by finitely
connected domains and denote by $E_j$ the domains obtained by filling
their holes. Then $\{E_j\}$ is an exhaustion of $U$, that is,
\[
 U=\bigcup_j E_j.
\]
Since $\varphi$ is univalent on $V_N$, each
$\varphi(\partial E_j)$ is a Jordan curve in $U$. Thus, by
exhaustion, $\varphi$ is univalent on $U$ and $\varphi(U)\subset U$.
Finally, $\varphi_N(\D)\subset U$ makes $U$ a fundamental set.

If $\varphi|_U$ is an automorphism, then the map
\[
 (\varphi_N|_U)^{-1}\circ\varphi_N:\D\to U
\]
equals the identity on $U$, hence on $\D$.
This would force $U=\D$ and make $\varphi$ an automorphism of $\D$.
\end{proof}

\begin{lemma}
\label{mdl:factorization}
Under the hypotheses of Lemma~\ref{mdl:hull}, define $T:H^\infty(U)\to H^\infty(U)$ by
\[
 Tf=f\circ\varphi,\qquad f\in H^\infty(U).
\]
Then
\begin{align}\label{pudeng}
  \sigma(C_\varphi)\setminus\{0\}
 =\sigma(T)\setminus\{0\}.   
\end{align}

Moreover, $C_\varphi$ is Ritt if and only if $T$ is Ritt.
\end{lemma}

\begin{proof}
Assume $N\ge1$. First note that since $V_N\subset U$, for $f\in H^\infty(U)$, the function $T^Nf=f\circ\varphi_N$ belongs to $H^\infty(\D)$. Thus $T^N$ can be seen as an operator $H^\infty(U)\to H^\infty(\D)$ with norm no larger than $1$.

For $\lambda\ne0$, put
\[
 P_\lambda=\sum_{k=0}^{N-1}\lambda^{-k-1}T^k.
\]
Then
\begin{align}\label{series}
 (\lambda I-T)P_\lambda=P_\lambda(\lambda I-T)
 =I-\lambda^{-N}T^N.    
\end{align}

Now suppose that $\lambda I-T$ is surjective. Then for any
$g\in H^\infty(\D)\subset H^\infty(U)$, there exists $f\in H^\infty(U)$
such that $(\lambda I-T)f=g$. Then by~\eqref{series},
\[
 f=P_\lambda g+\lambda^{-N}T^Nf\in H^\infty(\D).
\]
Thus $\lambda I-C_\varphi$ is surjective. Conversely, suppose that $\lambda I-C_\varphi$ is
surjective. For $g\in H^\infty(U)$, the function $\lambda^{-N}T^Ng$ belongs to $H^\infty(\D)$. So there exists $u\in H^\infty(\D)$ such that
$$(\lambda I-C_\varphi)u=\lambda^{-N}T^Ng.$$
Then again by \eqref{series}, $$(\lambda I-T)(P_\lambda g+u)=g.$$ Thus, the two operators $\lambda I-T$ and $\lambda I-C_\varphi$ are surjective simultaneously.

Moreover, if $(\lambda I-T)f=0$ for some $f\in H^\infty(U)$, then \eqref{series} gives that $f=\lambda^{-N}T^Nf$. Hence $f$ extends to a function in $H^\infty$, and this extension lies in the kernel of $\lambda I-C_\varphi$. It follows that $\lambda I-T$ and $\lambda I-C_\varphi$ are bijective simultaneously. Then the bounded
inverse theorem gives equality \eqref{pudeng}.

Finally, for $n\ge0$, we have
\[
 \|C_\varphi^{n+N+1}-C_\varphi^{n+N}\|\le \|T^{n+1}-T^n\|,
\]
and
\[
 \|T^{n+N+1}-T^{n+N}\|\le \|C_\varphi^{n+1}-C_\varphi^n\|.
\]
Both operators are contractions, so these inequalities give the claim on the Ritt property of $T$ and $C_\varphi$. 
\end{proof}

\Needspace{19\baselineskip}

We can now state the main theorem of this section, which contains
Theorem~\ref{thm:disk-core}.
  
\begin{theorem}\label{thm:dichotomy}
Let $\varphi:\D\to\D$ be holomorphic and not an automorphism.
Then the following conditions are equivalent:
\begin{enumerate}[label=\textup{(\arabic*)},ref=\textup{(\arabic*)}]
 \item
 $\sigma(C_\varphi)\ne\overline\D$;
 \item
 $C_\varphi$ is a Ritt operator;
 \item
 $K_\Phi=\Fix(\Phi)$;
 \item
 $\displaystyle
 \sup_{z\in\D}
 \rho(\varphi_{N+1}(z),\varphi_N(z))<1$
 for some integer $N\ge1$.
\end{enumerate}
\end{theorem}

\begin{proof}
\textup{(1)}$\Rightarrow$\textup{(2)} If $\varphi$ is elliptic, then $V_N$ is relatively compact in $\D$ for some $N>0$.
This is immediate for constant symbols and follows from Theorem~4 of~\cite{Zheng} otherwise. Since the spectrum and the Ritt property are invariant under similarity, we may assume without loss of generality that the fixed point of $\varphi$ is $0$.
Choose $0<r_0<1$ with $V_N\subset r_0\D$.
The Schwarz lemma gives
$|\varphi(z)|\le c|z|$ on $r_0\D$
for some $c\in(0,1)$.
And hence by the Schwarz--Pick lemma, for every $f\in H^\infty$ with $\|f\|_\infty\le1$,
\begin{align}\label{ell:norm-estimate}
 \|C_\varphi^{N+k}f-f(0)\|_\infty&\le2\sup_{z\in\D}|\varphi_{N+k}(z)|\nonumber\\
 &\le2r_0c^k
\end{align}
for $k>0$. Therefore,
\[
 k\|C_\varphi^{N+k+1}-C_\varphi^{N+k}\|
 \le 2kr_0(c^{k+1}+c^k)\to0.
\]
Thus $C_\varphi$ is Ritt in the elliptic case.

For a non-elliptic symbol, if $\sigma(C_\varphi)\ne\overline\D$, then by Theorem~\ref{ev:eventual} $\varphi$ is univalent on some $V_n$. Then Lemma~\ref{mdl:abel} and Lemma \ref{mdl:factorization} identify the nonzero
spectrum and the Ritt property of $C_\varphi$ with those of a translation operator $Q_\Omega$ on a simply connected proper domain $\Omega$. Thus, according to Theorem~\ref{thm:translation-dichotomy}, $Q_\Omega$, and hence $C_\varphi$, is Ritt.

\textup{(2)}$\Rightarrow$\textup{(3)} 
By~\eqref{ev:seminorm}, the Ritt condition gives
\[
 \|C_\varphi f-f\|_{K_\Phi}
 =\lim_{n\to\infty}\|C_\varphi^n(C_\varphi f-f)\|_\infty=0
\]
for all $f\in H^\infty$. Hence $\Phi(m)=m$ for every $m\in K_\Phi$.

\textup{(3)}$\Rightarrow$\textup{(4)} If \textup{(4)} failed, then
$$\sup_{z\in\D}
 \rho(\varphi_{n+1}(z),\varphi_n(z))
 =\sup_{z\in V_n}\rho(\varphi(z),z)=1$$
for every $n\ge1$. So we can choose $z_n\in V_n$ such that
$$\rho(z_n,\varphi(z_n))\ge\frac12.$$
By Lemma~\ref{lem:separation}, we may assume that the weak-$*$ closures
of $\{z_n\}$ and $\{\varphi(z_n)\}$ are disjoint. This means that
$\Phi$ fixes no point in the closure of $\{z_n\}$. However, since the set
of cluster points of $\{z_n\}$ is contained in $K_\Phi$, condition~\textup{(3)} fails.

\textup{(4)}$\Rightarrow$\textup{(1)} If $\sigma(C_\varphi)=\overline\D$, then by equation~\eqref{tr:minus-one}, $\|C_\varphi^{n+1}-C_\varphi^n\|=2$ for all $n>0$.
The Schwarz--Pick lemma therefore gives
\[
 2=\|C_\varphi^{n+1}-C_\varphi^n\|
 \le 2\sup_{z\in\D}\rho(\varphi_{n+1}(z),\varphi_n(z))\le2,
\]
and then \textup{(4)} fails.
\end{proof}

The preceding discussion also gives the following rigidity result for Ritt composition
operators.

\begin{corollary}\label{cor:composition-ritt}
Let $\varphi:\D\to\D$ be holomorphic and not an automorphism.
Then the following conditions are equivalent:
\begin{enumerate}[label=\textup{(\roman*)},ref=\textup{(\roman*)}]
 \item $C_\varphi$ is a Ritt operator;
 \item
 $\|C_\varphi^{n+1}-C_\varphi^n\|\to0$;
 \item
 $\|C_\varphi^{N+1}-C_\varphi^N\|<2$ for some integer $N\ge0$.
\end{enumerate}
\end{corollary}
\begin{proof}
The implications \textup{(i)}$\Rightarrow$\textup{(ii)}
$\Rightarrow$\textup{(iii)} are immediate. By~\eqref{tr:minus-one},
\textup{(iii)} implies $-1\notin\sigma(C_\varphi)$, so
Theorem~\ref{thm:dichotomy} gives~\textup{(i)}.
\end{proof}

\begin{remark}
By polynomial spectral mapping and Theorem~\ref{thm:dichotomy},
the conditions of Corollary~\ref{cor:composition-ritt} are also equivalent to
$\sigma(C_\varphi)\cap\partial\D\subset\{1\}$.
\end{remark}

\begin{corollary}\label{cor:uniform-iterates}
Let $\varphi:\D\to\D$ be holomorphic and not an automorphism, and let
$\eta\in\overline\D$ be its Denjoy--Wolff point. If
$\sigma(C_\varphi)\ne\overline\D$, then $\varphi_n$ converges uniformly
to $\eta$ on $\D$. 
\end{corollary}
\begin{proof}
In the elliptic case, conjugate $\varphi$ by a disk automorphism
taking its fixed point $\eta$ to $0$. Applying~\eqref{ell:norm-estimate}
to the identity function gives the conclusion.

Now suppose that $\varphi$ is non-elliptic.
Let $\tau_\eta(z)=(\eta+z)/(\eta-z)$ and write
\[
 F(w)=\tau_\eta\circ\varphi\circ\tau_\eta^{-1}(w).
\]
Then $F$ is a self-map of the right half-plane
$\mathbb H=\{w:\operatorname{Re}w>0\}$. Since $F$ is not an
automorphism, Julia's lemma on $\mathbb H$ shows that the map
\[
 P(w)=F(w)-w
\]
is also a self-map of $\mathbb H$.

Denote the iterates of $F$ by $F_n$. Recall that the pseudohyperbolic
distance on $\mathbb H$ is
\[
 \rho_{\mathbb H}(w_1,w_2)
 =\left|\frac{w_1-w_2}{w_1+\overline{w_2}}\right|.
\]
So for every $R>0$ and $w\in\mathbb H$ with $|w|\le R$,
Harnack's inequality for $\operatorname{Re}P(w)$ gives
\[
 \frac{\operatorname{Re}P(w)}{\operatorname{Re}w}
 \ge\frac{4\operatorname{Re}P(1)}{(|w+1|+|w-1|)^2}
 \ge\frac{\operatorname{Re}P(1)}{(R+1)^2}.
\]
Hence, on this set,
\[
 \rho_{\mathbb H}(w,F(w))
 =\frac{|P(w)|}{|2\operatorname{Re}w+P(w)|}
 \ge\frac{\operatorname{Re}P(w)}
          {2\operatorname{Re}w+\operatorname{Re}P(w)}
 \ge\frac{\operatorname{Re}P(1)}{2(R+1)^2+\operatorname{Re}P(1)}>0.
\]
However, by Theorem~\ref{thm:dichotomy} and Corollary~\ref{cor:composition-ritt},
\[
 \begin{aligned}
 \sup_{w\in F_n(\mathbb H)}\rho_{\mathbb H}(w,F(w))
 &=\sup_{z\in\D}\rho(\varphi_n(z),\varphi_{n+1}(z))\\
 &\le\|C_\varphi^{n+1}-C_\varphi^n\|\longrightarrow0.
 \end{aligned}
\]
Thus $F_n(\mathbb H)$ eventually avoids every bounded set. Since
$|\tau_\eta^{-1}(w)-\eta|=2/|w+1|$, this is equivalent to the
uniform convergence of $\varphi_n$ to $\eta$ on $\D$.
\end{proof}

\section{The spectral classification}\label{sec:classification}

This section focuses on the case $\sigma(C_\varphi)\ne\overline\D$, or
equivalently, $K_\Phi=\Fix(\Phi)$, for nonautomorphic symbols.
We treat elliptic, hyperbolic, and parabolic symbols in turn and
complete the proof of Theorem~\ref{thm:classification}.

The elliptic spectrum has been already determined by Zheng~\cite{Zheng}.
We here express this classification in terms of our limiting core $K_\Phi$.

\begin{proposition}\label{prop:elliptic}
Let $\varphi:\D\to\D$ be holomorphic and not an automorphism, with
fixed point $\eta\in\D$.
Then the following conditions are equivalent:
\begin{enumerate}[label=\textup{(\roman*)},ref=\textup{(\roman*)}]
 \item $\|\varphi_N\|_\infty<1$ for some $N\ge1$;
 \item $K_\Phi=\{\eta\}$;
 \item $K_\Phi=\Fix(\Phi)$.
\end{enumerate}
When these conditions hold,
\[
 \sigma(C_\varphi)=\{0,1\}\cup\{\varphi'(\eta)^k:k\ge1\}.
\]

Otherwise, $\sigma(C_\varphi)=\overline\D$.
\end{proposition}
\begin{proof}
The assertions are immediate for constant symbols. For nonconstant
symbols, the equivalence of \textup{(i)} and \textup{(iii)} and the
assertions about the spectrum follow directly from
Theorem~\ref{thm:dichotomy} and Theorem~4 in~\cite{Zheng}.
Now assume that \textup{(iii)} holds. By Theorem~\ref{thm:dichotomy}
and Corollary~\ref{cor:uniform-iterates}, $\varphi_n$ converges
uniformly to $\eta$ on $\D$. Since $\eta\in\D$, we have
$\|C_\varphi^n f-f(\eta)\|_\infty\to0$ for every $f\in H^\infty$.
Thus~\eqref{ev:seminorm} gives $\widehat f(m)=f(\eta)$ for every
$m\in K_\Phi$, proving \textup{(ii)}. Conversely, \textup{(ii)}
trivially implies \textup{(iii)}.
\end{proof}

For hyperbolic symbols, we have the following result.

\begin{theorem}\label{thm:hyperbolic-fixed}
Let $\varphi:\D\to\D$ be hyperbolic. Then $\Fix(\Phi)=\varnothing$.
\end{theorem}
\begin{proof}
For a hyperbolic symbol, the domain $\Sigma$ in
Lemma~\ref{mdl:abel} is a horizontal strip. See~\cite{Cowen1981}.
Thus $h$ has bounded imaginary part and satisfies $h\circ\varphi=h+1$. Let
\[
 g=\operatorname{e}^{i\pi h}.
\]
Then $g$ is invertible in $H^\infty$ and
$C_\varphi g=-g$. Assume that $m\in\M$ is a fixed point of $\Phi$. Then
\begin{align*}
m(g)=\Phi(m)(g)=m(C_\varphi g)=-m(g).
\end{align*}
Thus we have $m(g)=0$, which contradicts the invertibility of $g$.
\end{proof}

\begin{corollary}\label{cor:hyperbolic}
Let $\varphi:\D\to\D$ be hyperbolic and not an automorphism. Then
\[
 \sigma(C_\varphi)=\overline\D.
\]
Moreover, every point of $\partial\D$ is an eigenvalue of $C_\varphi$.
\end{corollary}
\begin{proof}
Since $K_\Phi$ is nonempty, Theorem~\ref{thm:hyperbolic-fixed} gives $\Fix(\Phi)\ne K_\Phi$ for every hyperbolic $\varphi$. So by Theorem~\ref{thm:disk-core}, $\sigma(C_\varphi)=\overline\D$.

An argument similar to that in the proof of
Theorem~\ref{thm:hyperbolic-fixed} shows that, for $t\in\mathbb R$,
the function $\operatorname{e}^{ith}$ is bounded and is an eigenvector
of $C_\varphi$ corresponding to the eigenvalue $\operatorname{e}^{it}\in\partial\D$.
\end{proof}

We finally turn to parabolic symbols. This is the most complicated
case, and the complete description of the spectra of composition
operators induced by parabolic self-maps is the main content of
Theorem~\ref{thm:classification}.

\begin{lemma}\label{graph:replacement}
Let $\Omega\subsetneq\C$ be a domain with $\Omega+1\subset\Omega$,
and put
\[
 \delta_n=\inf_{w\in\Omega+n}\dist(w,\C\setminus\Omega).
\]
If $\delta_N>0$ for some integer $N\ge1$, then there are an integer $K\ge1$
and a Lipschitz function $g:\mathbb R\to\mathbb R$ such that
\[
 \Omega+K\subset\Omega_g\subset\Omega,
 \qquad \Omega_g=\{x+iy:x>g(y)\}.
\]
Let $Q_\Omega$ and $Q_{\Omega_g}$ denote the operators induced by translation by $1$, as defined in Section 3, on $H^\infty(\Omega)$ and $H^\infty(\Omega_g)$, respectively. Then
\[
 \sigma(Q_\Omega)\setminus\{0\}
 =\sigma(Q_{\Omega_g})\setminus\{0\}.
\]
\end{lemma}

\begin{proof}
Put $\alpha=\delta_N/N$. Lemma~\ref{tr:clearance-estimate} gives
$\delta_n\ge\alpha n-\delta_N$ for $n\ge N$. Choose $0<\theta<\alpha$
and an integer $K\ge N$ with $\alpha(K-1)-\delta_N>1$, and define
\[
 g(y)=\inf_{x+iv\in\Omega}\left(x+K+\frac{|y-v|}{\theta}\right).
\]
Then
\[
 \Omega_g=\Omega+K+\{x+iy:x>0,\ |y|<\theta x\}.
\]
For a vector $x+iy$ in this cone, write $K+x=n+s$ with
$n\in\mathbb Z$ and $0\le s<1$. The estimate
\[
 |s+iy|<1+\theta x
 <\alpha(K+x-1)-\delta_N\le\delta_n
\]
gives $\Omega_g\subset\Omega$, while openness gives
$\Omega+K\subset\Omega_g$.
The defining infimum is either finite and $1/\theta$-Lipschitz, or
identically $-\infty$. The latter would give $\Omega_g=\C$, so
$g$ is finite and Lipschitz.

Finally, since $\Omega_g+1\subset\Omega_g$ and $\Omega+K\subset\Omega_g$,
the argument of Lemma~\ref{mdl:factorization} gives
the equality of nonzero spectra of the two operators.
\end{proof}

\vspace{\baselineskip}

\begin{proof}[Proof of Theorem~\ref{thm:classification}]
Proposition~\ref{prop:elliptic} settles the elliptic case, and
Corollary~\ref{cor:hyperbolic} excludes the hyperbolic case.
Thus it remains to treat parabolic nonautomorphic symbols $\varphi$.

Since $K_\Phi=\Fix(\Phi)$, Theorems~\ref{thm:disk-core}
and~\ref{ev:eventual} show that $\varphi$ is univalent on some iterate
image $V_n$. By Lemma~\ref{mdl:hull}, we can therefore choose a
fundamental set $U_0$ containing $V_N$ for some $N>0$, on which
$\varphi$ is univalent. Lemma~\ref{mdl:abel} gives a conformal map
$h:U_0\to\Omega_0$, where $\Omega_0+1\subsetneq\Omega_0$ and
\[
 h\circ\varphi(z)=h(z)+1
\]
for $z\in U_0$. Then by Lemma~\ref{mdl:factorization},
\[
 \sigma(Q_{\Omega_0})=\sigma(C_\varphi)\ne\overline\D.
\]
Theorem~\ref{thm:translation-dichotomy} therefore gives $\delta_N>0$ for some $N>0$. Choose $\Omega_g$ as in
Lemma~\ref{graph:replacement}, and put $U=h^{-1}(\Omega_g)$. Then $U$ is a fundamental set for $\varphi$, and
\[
 \sigma(C_\varphi)=\sigma(Q_{\Omega_g}).
\]

Put
\[
 d_g(t)=\sup_{y\in\mathbb R}[g(y+t)-g(y)],
 \qquad t\in\mathbb R.
\]
Since $g$ is Lipschitz, so is $d_g$. Moreover,
\[
 \begin{aligned}
 d_g(s+t)
 &\le\sup_y[g(y+s+t)-g(y+s)]\\
 &\quad+\sup_y[g(y+s)-g(y)]\\
 &=d_g(t)+d_g(s).
 \end{aligned}
\]
Thus $d_g$ is subadditive. So it follows from~\cite[Lemma~2.3]{KonigMilman} that the limit
\[
 a=\lim_{t\to\infty}
 \frac{\sup_y[g(y+t)-g(y)]}{t}
 =\lim_{t\to+\infty}\frac{d_g(t)}{t}
\]
exists. Also, since
\[
 \inf_y[g(y+t)-g(y)]=-d_g(-t),
\]
it follows in the same way that the limit
\[
 b=\lim_{t\to\infty}\frac{\inf_y[g(y+t)-g(y)]}{t}=\lim_{t\to-\infty}\frac{d_g(t)}{t}
\]
exists. Obviously, we have $b\le a$. 

Define
\[
 \Sigma_g=\{-r(1+ic):r\ge0,\ b\le c\le a\}.
\]
We claim that
\begin{equation}\label{graph:spectrum}
 \sigma(Q_{\Omega_g})=\{0\}\cup\operatorname{e}^{\Sigma_g},
\end{equation}
and this would finish the proof.

To this end, let 
\[
\mathcal V= \{x+iy : x>d_g(y)\}.
\]
For each $\zeta\in\mathcal V$, define
\[
 T_\zeta f(w)=f(w+\zeta),\qquad f\in H^\infty(\Omega_g).
\]
By the definition of $\mathcal V$, $T_\zeta$ gives an operator on $H^\infty(\Omega_g)$ for each $\zeta\in\mathcal V$. Moreover, since $d_g$ is continuous and subadditive, we have $\mathcal V+\mathcal V\subset\mathcal V$.
Thus
\[
 T_{\zeta_1}T_{\zeta_2}=T_{\zeta_1+\zeta_2}
\]
for $\zeta_1,\zeta_2\in\mathcal V$.
Let
\[
 \mathcal B_g
 =\overline{\operatorname{span}
   \bigl(\{I\}\cup\{T_\zeta : \zeta\in\mathcal V\}\bigr)},
\]
where the closure is taken in the operator norm.
Then $\mathcal B_g$ is a unital commutative Banach algebra
containing $Q_{\Omega_g}=T_1$.

For each $\zeta\in\mathcal V$, choose $\epsilon>0$ such that
$\zeta+\epsilon\D\subset\mathcal V$. Then
$w+\zeta+\epsilon\D\subset\Omega_g$ for every $w\in\Omega_g$. By Cauchy's estimates, we have
\[
 f(w+\zeta+\xi)
 =f(w+\zeta)+\xi f'(w+\zeta)+O(|\xi|^2)
\]
as $\xi\to0$, uniformly for $w\in\Omega_g$ and
$\|f\|_\infty\le1$. Hence the map
$\zeta\mapsto T_\zeta$ is holomorphic in the operator norm
on $\mathcal V$.

Let $M(\mathcal B_g)$ denote the maximal ideal space of $\mathcal B_g$. Then for $\chi\in M(\mathcal B_g)$ with $\chi(T_1)\ne0$, the function
\[
 F(\zeta)=\chi(T_\zeta)
\]
is holomorphic on $\mathcal V$ and satisfies
\[
 F(\zeta_1+\zeta_2)=F(\zeta_1)F(\zeta_2)
\]
for $\zeta_1,\zeta_2\in\mathcal V$. Thus we have
\[
 \chi(T_\zeta)=F(\zeta)=\operatorname{e}^{\lambda\zeta}
\]
for $\zeta\in\mathcal V$, where $\lambda=\frac{F'(1)}{F(1)}$.
Write $\lambda=u+iv$. Since
\[
 |\operatorname{e}^{\lambda\zeta}|
 =|\chi(T_\zeta)|\le\|T_\zeta\|\le1
\]
for every $\zeta=x+iy\in\mathcal V$, we have
\[
 ux-vy\le0
\]
whenever $x>d_g(y)$.
Taking $\zeta=1$ gives $u\le0$.
Moreover, taking $x=d_g(y)+1$ gives
\[
 u(d_g(y)+1)-vy\le0,\qquad y\in\mathbb R.
\]
Dividing by $y$ and letting $y\to+\infty$ and $y\to-\infty$,
respectively, we obtain
\[
 au\le v\le bu.
\]
Thus $\lambda\in\Sigma_g$ and
$\chi(Q_{\Omega_g})=\operatorname{e}^{\lambda}$. Therefore,
\[
 \begin{aligned}
 \sigma(Q_{\Omega_g})
 &\subset\sigma_{\mathcal B_g}(Q_{\Omega_g})\\
 &=\{\chi(T_1):\chi\in M(\mathcal B_g)\}\\
 &\subset\{0\}\cup\operatorname{e}^{\Sigma_g}.
 \end{aligned}
\]

For the reverse inclusion, suppose that
$\mu=\operatorname{e}^{-r(1+ic)}\notin\sigma(Q_{\Omega_g})$
for some $r>0$ and $c\in[b,a]$.
Let $L$ be a Lipschitz constant for $g$ and put
\[
 p_y=g(y)-1+iy,\qquad y\in\mathbb R.
\]
Then
\[
 \dist(p_y,\Omega_g)\ge(1+L^2)^{-1/2}.
\]
Taking $a=p_y$ in~\eqref{tr:g-definition} on $\Omega_g$ gives
\[
 \|g_{p_y,\mu}\|_\infty
 \le\|(Q_{\Omega_g}-\mu I)^{-1}\|
       \left\|\frac1{w-p_y}\right\|_\infty
 =\frac{\|(Q_{\Omega_g}-\mu I)^{-1}\|}
        {\dist(p_y,\Omega_g)}.
\]
Thus by the explicit expression for
$C_{a,\lambda}$ at the end of the proof of
Lemma~\ref{tr:continuation}, the constant in
\eqref{tr:normalized-bound} can be chosen
independently of $y$. By Lemma~\ref{tr:monomial}, there is a $\nu$ with $\operatorname{e}^\nu=\mu$ such that
\[
 |\operatorname{e}^{\nu(w-p_y)}|=|h_{p_y,\mu}(w)|
 \le C_\mu\bigl(1+\operatorname{e}^{-2\pi(\operatorname{Im}w-y)}\bigr)
\]
for $w\in\Omega_g$ and $y\in\mathbb R$.
Substituting $w=g(y+t)+1+i(y+t)$ and taking logarithms gives
\[
 -r\bigl(g(y+t)-g(y)\bigr)-t\operatorname{Im}\nu
 \le\log C_\mu+2r+\log(1+\operatorname{e}^{-2\pi t}).
\]
Taking the supremum over $y$ and dividing by $t$, we obtain
\[
 r\frac{d_g(-t)}{t}-\operatorname{Im}\nu
 \le\frac{\log C_\mu+2r+\log(1+\operatorname{e}^{-2\pi t})}{t}
\]
for $t>0$, with the inequality reversed for $t<0$.
Letting $t\to+\infty$ and $t\to-\infty$,
respectively, we obtain
\[
 0\le\operatorname{Im}\nu+rb\le\operatorname{Im}\nu+ra\le2\pi.
\]

By openness of the resolvent set and~\eqref{tr:normalized-parameter}
with $\xi=is$ at the base point $p_0$, the same inequalities hold
with $\nu$ replaced by $\nu+is$ for all sufficiently small real $s$.
Thus neither of the two outer inequalities can be an equality, so
\[
 0<\operatorname{Im}\nu+rb\le\operatorname{Im}\nu+ra<2\pi.
\]
Since $c\in[b,a]$, we have
\[
 0<\operatorname{Im}\nu+rc<2\pi.
\]
On the other hand,
$\operatorname{e}^\nu=\mu=\operatorname{e}^{-r(1+ic)}$
implies $\operatorname{Im}\nu+rc\in2\pi\mathbb Z$, a contradiction.

Thus $\operatorname{e}^{-r(1+ic)}\in\sigma(Q_{\Omega_g})$
for every $r>0$ and $c\in[b,a]$. Letting $r\to0^+$ and
$r\to\infty$ and using the closedness of the spectrum, we see
that both $1$ and $0$ belong to $\sigma(Q_{\Omega_g})$.
This proves~\eqref{graph:spectrum} and hence
\eqref{eq:classification-spirals}.
\end{proof}

\section{Boundary regularity and examples}\label{sec:examples}

The main purpose of this section is to show that, when a parabolic
self-map is analytic at its Denjoy--Wolff point, the description of
the spectrum given in Theorem~\ref{thm:classification} takes a simpler
form. This is the content of the following theorem.

\begin{theorem}\label{thm:analytic-parabolic}
Let $\varphi:\D\to\D$ be a parabolic nonautomorphic map with
Denjoy--Wolff point $\eta\in\partial\D$. Suppose that $\varphi$
is analytic at $\eta$. Then the following assertions hold.
\begin{enumerate}[label=\textup{(\roman*)}]
 \item If $\operatorname{Re}(\eta\varphi''(\eta))>0$ and $\varphi_n$
converges uniformly to $\eta$ on $\D$, then the two asymptotic slopes in
Theorem~\ref{thm:classification} coincide and are given by
\[
 a=b=\frac{\operatorname{Im}(\eta\varphi''(\eta))}
          {\operatorname{Re}(\eta\varphi''(\eta))},
\]
and hence
\[
 \sigma(C_\varphi)=\{0\}\cup\{\operatorname{e}^{-t\eta\varphi''(\eta)}:t\ge0\}.
\]
 \item Otherwise, $\sigma(C_\varphi)=\overline\D$.
\end{enumerate}
\end{theorem}

\begin{proof}
We use the notation in the proof of Corollary~\ref{cor:uniform-iterates}
to work in the right half-plane. Thus
\[
 F(w)=\tau_\eta\circ\varphi\circ\tau_\eta^{-1}(w)=w+P(w)
\]
for $w\in\mathbb H$. Writing $z=\tau_\eta^{-1}(w)$, we have
\[
 P(w)=\tau_\eta(\varphi(z))-\tau_\eta(z)
 =\frac{2\eta(\varphi(z)-z)}
        {(\eta-\varphi(z))(\eta-z)}.
\]
Since $\varphi$ is analytic at $\eta$ with
$\varphi(\eta)=\eta$ and $\varphi'(\eta)=1$, we have
\[
 \varphi(z)=z+\frac{\varphi''(\eta)}{2}(z-\eta)^2
 +O((z-\eta)^3)
\]
in a neighborhood of $\eta$. Consequently, $P$ is analytic at infinity with the
Laurent expansion
\begin{equation}\label{tttd}
 P(w)=\alpha+\frac{c}{w}+O(w^{-2})
\end{equation}
in a neighborhood of $\infty$, where $\alpha=\eta\varphi''(\eta)$.
We shall not need the explicit expression for the constant $c$.
Since $\operatorname{Re}P>0$ on $\mathbb H$, we have
$\operatorname{Re}\alpha\ge0$.

\textup{(i)} First suppose that $\operatorname{Re}\alpha>0$ and that
$\varphi_n$ converges uniformly to $\eta$ on $\D$. As observed in the
proof of Corollary~\ref{cor:uniform-iterates}, the sets $F_n(\mathbb H)$
then eventually avoid every bounded set. So by~\eqref{tttd} there exists some $N\ge1$ such that
\[
 \operatorname{Re}P(w)\ge\tfrac12\operatorname{Re}\alpha
\]
for all $w\in F_n(\mathbb H)$ and $n\ge N$.
Thus, for every $z\in\mathbb H$ and $n\ge N$, we have
\begin{align*}
 \operatorname{Re}F_{n+1}(z)&=\operatorname{Re}F_n(z)+\operatorname{Re}P(F_n(z))\\
 &\ge\operatorname{Re}F_n(z)+\tfrac12\operatorname{Re}\alpha.
\end{align*}
Iterating this inequality gives
\[
 \operatorname{Re}F_{N+k}(z)
 \ge\operatorname{Re}F_N(z)+\frac{k}{2}\operatorname{Re}\alpha
 >\frac{k}{2}\operatorname{Re}\alpha
\]
for every $z\in\mathbb H$ and $k\ge1$. Hence every sufficiently far
right half-plane
\[
 \mathbb H_R=\{w:\operatorname{Re}w>R\}
\]
contains an entire iterate image, and $F'(w)=1+O(w^{-2})$ makes $F$ univalent there.

To compute the spectrum, apply Theorem~4.12 of~\cite{BourdonShapiro1997}
on $\mathbb H_R$ for sufficiently large $R$. We obtain a function $h$
holomorphic on $\mathbb H_R$ and continuous on $\overline{\mathbb H_R}$
such that
\[
 h\circ F=h+1
\]
and
\[
 h(w)=\frac{w}{\alpha}+\kappa\log(w+1)+B(w),
\]
where $\kappa=-c/\alpha^2$ and $B\in H^\infty(\mathbb H_R)$.

By Cauchy's estimate,
\[
 |B'(w)|\le
 \frac{2\|B\|_\infty}{\operatorname{Re}w-R}.
\]
Consequently,
\[
 \lim_{\operatorname{Re}w\to+\infty}h'(w)
 =\frac1\alpha.
\]

Since $\operatorname{Re}(1/\alpha)>0$, there exists a sufficiently
large $R'>R$ such that $h$ is univalent on a neighborhood of
$\overline{\mathbb H_{R'}}$ and the function
\[
 t\mapsto\operatorname{Im}h(R'+it)
\]
is a strictly increasing bi-Lipschitz homeomorphism
of $\mathbb R$ onto itself. Denote its inverse by $t(y)$
and put
\[
 g(y)=\operatorname{Re}h(R'+it(y)).
\]
Then $g$ is Lipschitz and
\[
 h(\mathbb H_{R'})=\Omega_g=\{x+iy:x>g(y)\}.
\]
Since
\[
 h(R'+it(y))=g(y)+iy,
\]
multiplying both sides by $\alpha$ and taking real parts
gives
\[
 \begin{aligned}
 \operatorname{Re}\alpha\,g(y)
 -\operatorname{Im}\alpha\,y
 &=R'+\operatorname{Re}\bigl(
 \alpha\kappa\log(R'+1+it(y))\bigr)\\
 &\quad+\operatorname{Re}\bigl(
 \alpha B(R'+it(y))\bigr).
 \end{aligned}
\]
Let $L$ be a Lipschitz constant for $t(y)$. Since
\[
 \begin{aligned}
 &|\log(R'+1+it(y+s))-\log(R'+1+it(y))|\\
 &\qquad\le
 \log\left(1+\frac{L|s|}{R'+1}\right)+\pi,
 \end{aligned}
\]
we obtain
\[
 \begin{aligned}
 &\left|\operatorname{Re}\alpha
 \bigl(g(y+s)-g(y)\bigr)
 -\operatorname{Im}\alpha\,s\right|\\
 &\qquad\le
 |\alpha\kappa|
 \left(\log\left(1+\frac{L|s|}{R'+1}\right)+\pi\right)
 +2|\alpha|\|B\|_\infty.
 \end{aligned}
\]
Dividing by $s>0$ and letting $s\to\infty$, we obtain
\[
 \lim_{s\to\infty}\frac{g(y+s)-g(y)}{s}
 =\frac{\operatorname{Im}\alpha}
        {\operatorname{Re}\alpha}
\]
uniformly in $y$. Hence
\[
 a=b=\frac{\operatorname{Im}\alpha}
          {\operatorname{Re}\alpha}.
\]

Since $\tau_\eta^{-1}(\mathbb H_{R'})$ is invariant and contains an entire
iterate image, the argument of Lemma~\ref{mdl:factorization} identifies
the nonzero spectra of $C_\varphi$ and $Q_{\Omega_g}$. Then, by the
formula for $\sigma(Q_{\Omega_g})$ in the proof of
Theorem~\ref{thm:classification},
\[
 \sigma(C_\varphi)\setminus\{0\}
 =\{\operatorname{e}^{-t\alpha}:t\ge0\}.
\]
As $\operatorname{Re}\alpha>0$, these values tend to zero as
$t\to\infty$, and closedness of the spectrum proves \textup{(i)}.

For \textup{(ii)}, suppose that $\sigma(C_\varphi)\ne\overline\D$. By Corollary~\ref{cor:uniform-iterates},
$\varphi_n$ converges uniformly to $\eta$ on $\D$. So it remains to show
that $\operatorname{Re}\alpha>0$.

If $\operatorname{Re}\alpha=0$, then by~\eqref{tttd} we have
\[
 \operatorname{Im}c=\lim_{|y|\to\infty}y\operatorname{Re}P(iy).
\]
Since $\operatorname{Re}P(iy)\ge0$ for all sufficiently large $|y|$,
letting $y$ tend to $+\infty$ and $-\infty$ in the above formula gives
$\operatorname{Im}c\ge0$ and $\operatorname{Im}c\le0$, respectively.
Thus $\operatorname{Im}c=0$, and hence $c$ is real.
Moreover, by Harnack's inequality,
\[
 \operatorname{Re}P(x)\ge\frac{\operatorname{Re}P(1)}{x}
\]
for $x\ge1$. Therefore, by~\eqref{tttd},
\[
 c=\lim_{x\to+\infty}x\operatorname{Re}P(x)
 \ge\operatorname{Re}P(1)>0.
\]

Now, since $\sigma(C_\varphi)\ne\overline\D$, it follows from
Theorem~\ref{thm:dichotomy} that
there exists an integer $n\ge1$ such that
\[
 \sup_{w\in\mathbb H}\rho_{\mathbb H}(F_n(w),F_{n+1}(w))<1.
\]
For this fixed $n$ and any $y>0$, take $w_y=y^{-2}+iy$.
By~\eqref{tttd}, a simple induction gives
\[
 F_k(w_y)=w_y+\alpha k+\frac{kc}{iy}+O(y^{-2})
\]
as $y\to+\infty$ for every fixed positive integer $k$.
Since $c$ is real and $\operatorname{Re}\alpha=0$, we have
\[
 \operatorname{Re}F_n(w_y)=O(y^{-2}),
\]
whereas
\[
 P(F_n(w_y))
 =\alpha+\frac{c}{iy}+O(y^{-2}).
\]
Since $c>0$, it follows that
\[
 \lim_{y\to+\infty}
 \frac{\operatorname{Re}F_n(w_y)}{|P(F_n(w_y))|}=0.
\]
Consequently,
\[
 \rho_{\mathbb H}(F_n(w_y),F_{n+1}(w_y))
 =\frac{|P(F_n(w_y))|}
 {|2\operatorname{Re}F_n(w_y)+P(F_n(w_y))|}\to1
\]
as $y\to+\infty$, a contradiction. Thus $\operatorname{Re}\alpha>0$.
\end{proof}

To conclude this paper, we give some concrete examples. The first
example shows that the uniform convergence condition in
Theorem~\ref{thm:analytic-parabolic}\textup{(i)} is necessary.

\begin{example}
Let
\[
 \psi_1(z)=\frac{1+z}{3-z},\qquad
 \psi_2(z)=\frac{1+4z-z^2}{5-z^2}.
\]
Both maps are holomorphic on a neighborhood of $\overline\D$ and have
Denjoy--Wolff point $1$, with
\[
 \psi_j'(1)=\psi_j''(1)=1, \qquad j=1,2.
\]
For $\psi_1$ the convergence to $1$ is uniform, whereas
$\psi_2(-1)=-1$ prevents uniform convergence on $\D$.
Thus, by Theorem~\ref{thm:analytic-parabolic}\textup{(i)} and
Corollary~\ref{cor:uniform-iterates}, respectively,
\[
 \sigma(C_{\psi_1})=[0,1],\qquad
 \sigma(C_{\psi_2})=\overline\D.
\]
The same first and second derivatives at the Denjoy--Wolff point
therefore need not give the same spectrum without the global condition.
\end{example}

The next example shows that continuity at the Denjoy--Wolff point,
even together with uniform convergence of the iterates on $\D$,
does not force the spectrum to be a single spiral.

\begin{example}
Let
\[
 h(z)=\sqrt{\frac{1+z}{1-z}},\qquad z\in\D,
\]
where the principal branch of the square root is taken.
Then $h$ maps $\D$ conformally onto
\[
 \Omega=\{x+iy:x>|y|\}.
\]
Since $\Omega+1\subsetneq\Omega$, the map
\[
 \varphi(z)=h^{-1}(h(z)+1)
 =\frac{(h(z)+1)^2-1}{(h(z)+1)^2+1}
\]
is a univalent nonautomorphic self-map of $\D$.

Clearly, $h\circ\varphi=h+1$, and hence
\[
 \varphi_n(z)=\frac{(h(z)+n)^2-1}{(h(z)+n)^2+1}.
\]
Since
\[
 \operatorname{Re}\bigl((h(z)+n)^2\bigr)
 =\operatorname{Re}(h(z)^2)+2n\operatorname{Re}h(z)+n^2
 >n^2,
\]
we have
\[
 \sup_{z\in\D}|\varphi_n(z)-1|
 =\sup_{z\in\D}\frac{2}{|(h(z)+n)^2+1|}
 \le\frac{2}{n^2+1}\longrightarrow0.
\]
Thus $\varphi_n$ converges uniformly to the Denjoy--Wolff
point $1$ on $\D$. Moreover, since $h(z)\to\infty$ as
$z\to1$, we have
\[
 \lim_{z\to1}\frac{1-\varphi(z)}{1-z}
 =\lim_{z\to1}\frac{h(z)^2+1}{(h(z)+1)^2+1}=1.
\]
Therefore, $\varphi$ is parabolic and extends continuously
to its Denjoy--Wolff point, with angular derivative $1$.

In this example, we can take $\Omega_g=\Omega$ with $g(y)=|y|$, so $a=1$ and $b=-1$. Therefore, 
\[
 \sigma(C_\varphi)=\{0\}\cup
 \{\operatorname{e}^{-r(1+ic)}:r\ge0,\ -1\le c\le1\}.
\]
This family of logarithmic spirals has nonempty interior
and meets $\partial\D$ only at $1$.
\end{example}

\end{CJK}

\end{document}